\documentclass[11pt,letterpaper]{article}
\usepackage[margin=1in]{geometry}
\usepackage{amsmath,amssymb,amsthm,graphicx,xcolor,tikz}
\usepackage{microtype}
\usepackage{booktabs,array}
\usepackage{dsfont}
\usepackage{float}
\usepackage{url}
\definecolor{linktone}{HTML}{1B4965}
\usepackage[colorlinks=true,allcolors=linktone,
  bookmarksnumbered=true,pdfauthor={Heshun Fan},
  pdftitle={Feedback Bits and Sampling Cost in Multi-Metric Sequential Evaluation}]{hyperref}
\newcommand{\R}{\mathbb R}
\newcommand{\E}{\mathbb E}
\newcommand{\Prb}{\mathbb P}
\newcommand{\F}{\mathcal F}
\newcommand{\one}{\mathds{1}}
\newcommand{\Aset}{\mathrm{Act}}
\newcommand{\Vsp}{\mathcal V}
\newcommand{\Ov}{\mathrm{Ov}}
\newcommand{\Waste}{\mathcal W}
\newcommand{\norm}[1]{\lVert #1\rVert}
\newcommand{\floor}[1]{\lfloor #1\rfloor}
\newcommand{\ceil}[1]{\lceil #1\rceil}
\newcommand{\st}{^{\top}}
\newcommand{\Dr}{\mathrm{def}}
\newcommand{\En}{\mathrm{ent}}
\newcommand{\Full}{\mathrm{long}}
\newcommand{\Quick}{\mathrm{short}}
\newcommand{\disp}{\mathbf{d}}
\newcommand{\suppset}{\Omega}
\newcommand{\win}{\mathrm{Win}}
\newcommand{\Good}{\mathrm{Good}}
\newcommand{\po}{\mathrm{Pub}}
\newcommand{\re}{\mathrm{Rec}}
\newcommand{\flw}{\mathrm{Full}}
\newcommand{\Pro}{\mathrm{Proj}}
\newcommand{\Nul}{\mathrm{Zero}}
\DeclareMathOperator{\Var}{Var}
\DeclareMathOperator{\spn}{span}
\DeclareMathOperator{\range}{range}

\newcommand{\unit}{\mathbf{e}}
\newtheorem{mainthm}{Theorem}

\newtheorem{lem}{Lemma}
\newtheorem{prop}{Proposition}
\theoremstyle{definition}
\newtheorem{defn}{Definition}
\newtheorem{example}{Example}

\floatstyle{ruled}
\newfloat{algorithm}{ht}{loa}
\floatname{algorithm}{Algorithm}
\newcounter{instruction}
\newcommand{\step}[2][0]{\par\noindent\stepcounter{instruction}%
  \hangindent=\dimexpr 1.9em+#1em\relax\hangafter=1%
  \makebox[1.45em][r]{\scriptsize\theinstruction}\hspace{.45em}\hspace{#1em}#2\strut}
\newcommand{\arx}[1]{\href{https://arxiv.org/abs/#1}{arXiv:#1}}
\newcommand{\pubdoi}[1]{\href{https://doi.org/#1}{\nolinkurl{doi:#1}}}

\title{\bfseries Feedback Bits and Sampling Cost in\\Multi-Metric Sequential Evaluation}
\author{Heshun Fan\\[3pt]
  \normalsize School of Mathematics and Statistics\\
  \normalsize Huazhong University of Science and Technology, Wuhan, China\\
  \normalsize\href{mailto:U202410055@hust.edu.cn}{\texttt{U202410055@hust.edu.cn}}}
\date{}
\begin{document}
\maketitle

\begin{abstract}
We study a scheduler that draws samples one at a time, choosing each
sample's type before observing its outcome. An evaluator observes the
outcome, updates several scores, and reports a public summary. Each
metric locks permanently when its score first reaches or exceeds a
target~$\ell$. Let $v\ell$ denote the linear programming benchmark
based on mean gains. We ask how many bits of feedback the scheduler
needs before the first lock, in the worst case, to keep expected
sampling cost at most $v\ell+K$ for a fixed constant~$K$.

Assume that potential observations are independent and that each action
has a known, finitely supported law with strictly positive mean gains
in every metric. Suppose the optimal allocation is unique and a
strictly positive optimal dual vector exists. Call the actions used by
this allocation active. Bounded expected excess cost is attainable if
and only if each active action's increment lies almost surely in the
linear span of the active mean vectors. Otherwise, even full feedback
leaves an expected excess cost of $\Theta(\sqrt{\ell})$.

When this condition holds, let $r$ be the dimension of the space of
fluctuations hidden by the public summaries. For every sufficiently
large fixed~$K$, the minimum worst-case feedback budget is
$\tfrac{r-\chi}{2}\log_2\ell+O_K(1)$ bits. A support condition
determines whether the timing of the first lock can absorb one hidden
direction ($\chi=1$) or none ($\chi=0$).

In a two-score example with multiple optimal allocations and target
$\ell=n$, the minimum expected excess cost with a budget of $b$ bits
is $\Theta(1+n^{1/4}2^{-b})$, uniformly over all integers $n\ge1$
and $b\ge0$. Consequently, the minimum feedback budget is
$\tfrac14\log_2 n+O_K(1)$ bits for every sufficiently large fixed~$K$.

In an independent confirmation study of paired policy evaluation at
$\ell=2048$, the mean gap between the first and last locks fell from
$33.43$ rounds under the public-prediction baseline to $13.80$ rounds
under recursive correction. The corresponding reduction in mean
sampling cost was only $0.0105\%$.
\end{abstract}

\section{Introduction}\label{sec:intro}
At each round a scheduler chooses which type of sample to buy before
observing the outcome. The evaluator sees the outcome and updates
several scores, while the scheduler sees only a public summary. Each
additional yes-or-no answer about the private data costs one feedback
bit. A metric \emph{locks} the first time its score reaches the
target~$\ell$, and the lock stays in place even if the score later
drops below~$\ell$. Sampling continues until every metric has locked
or the sampling budget runs out, but we count bits only up to the
first lock.

The central question is how much feedback suffices to keep expected
sampling cost within a fixed additive constant of the cost predicted
by mean gains. When the optimal allocation is unique, we characterize
the models in which this is possible and determine the minimum
feedback budget required.

\subsection{Information available to the scheduler}
Suppose several teams share an evaluation service. The scheduler may
then have to allocate work without seeing individual results, while
the evaluator can still report which metrics have locked. We treat
these lock indicators as public. If the scheduler must wait for a
private reply before choosing its next sample, transmitting that
reply can delay the next round. The timing of a message can itself
reveal private information, so we charge for the evaluator's choice
of when to send it. After the first lock we allow full disclosure of
the paid observations, which isolates the value of earlier feedback.

\paragraph{Paired policy evaluation.}
Consider a simulator in which an entrant tries to reach an area
guarded by a defender. To compare new policies for the two roles, we
play all four pairings of old and new policies from the same starting
state, and the simulator charges one unit per segment of play. Each
of the four games first runs for one segment. Three of them end
there. Finishing the fourth would take $36$ more, for a total of
$40$ segments. Whether those $36$ segments are worth paying for
depends on which comparison still needs evidence.

Before seeing the next starting state, the scheduler chooses either
a short round or a complete round. At the first inspection, after
four segments, the evaluator assigns each comparison its least
favorable value over the two possible results of the unfinished
game. A short round ends there. In a complete round, if both
metrics have locked by the first inspection, the run also ends
after four segments. Otherwise the evaluator finishes the fourth
game and replaces each provisional value with the observed contrast.
Section~\ref{sec:bet} explains how the betting rule turns a capital
threshold~$h$ into a score target $\ell=\ln h$ and controls errors
across the comparisons.

\subsection{Main results}
Replacing each score increment by its mean yields a linear program
with minimum cost $v\ell$ for bringing every score to~$\ell$. Our
target is an expected cost of at most $v\ell+K$ for a sufficiently
large fixed constant~$K$, under a bit budget that holds on every path.

Over a number of rounds proportional to~$\ell$, fluctuations are
typically of order $\sqrt\ell$, and describing one of them to
constant accuracy takes about $\log_2\sqrt\ell$ bits. Only the part
that the scheduler cannot observe needs to be reported. Given a
unique optimal allocation, call the actions it uses \emph{active}. For each
active action, take the differences between increments that share the
same public summary. Taken over all active actions, these differences
span the \emph{hidden space}. Its dimension~$r$ is the number of
independent directions that the public data cannot resolve.

One direction may need no message at all. If the scheduler can
advance along it and keep transverse errors under control using
public data alone, the first lock signals when to stop advancing
along that direction. We call such a direction \emph{absorbable}
and set $\chi=1$ if one exists and $\chi=0$ otherwise. Public noise
can change the bit budget even when the hidden space is fixed.
In Example~\ref{ex:public}, a public fluctuation moves a coordinate
that the remaining action cannot correct, so the first lock can no
longer absorb a direction and $\chi$ drops to zero.

When there are several optimal allocations, a different mechanism appears.
In our two-score example, the scheduler can use public samples until
a fluctuation of order $\sqrt\ell$ calls for roughly $\sqrt\ell$
corrective draws. Only these draws add private noise, whose typical
size is therefore $\ell^{1/4}$, and resolving it to constant accuracy
takes $\tfrac14\log_2\ell+O(1)$ bits.

We assume independent draws from fixed finite-support distributions
with strictly positive mean gains, and we require a strictly positive
optimal dual vector. The sampling budget grows linearly in~$\ell$
with a sufficiently large coefficient.
\begin{enumerate}
\item If the mean matrix is square and invertible and the optimal allocation
is positive, the minimum feedback budget is $(r-\chi)\log_2\ell/2+O_K(1)$
bits (Theorem~\ref{thm:square}).
\item In a rectangular model with a unique optimal allocation, the
same formula holds in active coordinates unless active increments can
leave the span of their means, in which case even full feedback
leaves $\Theta(\sqrt\ell)$ excess cost (Theorem~\ref{thm:rect}).
\item With multiple optima, the optimal excess cost in a two-score
model is of order $1+\ell^{1/4}2^{-b}$ for every bit budget~$b$ and
every integer target (Theorem~\ref{thm:quarter}).
\item In paired policy simulations, recursive correction shortened
the gap between locks, but the cost saving was small at $\ell=2048$
and there was no clear saving at $h=240$, corresponding to
$\ell\simeq5.48$ (Section~\ref{sec:exp}).
\end{enumerate}

\subsection{Related work}\label{sec:related}
Table~\ref{tab:related} compares several settings in terms of what a
message can reveal and how performance is measured.

\paragraph{Decentralized sequential tests.}
For Brownian signals with constant drifts, Fellouris and Moustakides
\cite[Theorem~1, Eq.~(24)]{fm} bound the expected delay relative to a
centralized sequential probability ratio test, using one bit at each
local crossing. Yilmaz and Wang \cite[Theorem~1]{yw} encode overshoots
in the timing of pulses. At a fixed average message rate, the excess
expected delay relative to the centralized test stays bounded if the
timing resolution grows at least logarithmically in the inverse error
probabilities. Xing and Fellouris \cite[Secs.~II-C and II-E]{xf} treat
asynchronous decisions when the controller samples one stream at a
time. In our model, a single sample can update every score, and the
timing of a private reply counts toward the bit budget before the first
lock.

\paragraph{Control and communication with limited feedback.}
For certain common-message broadcast channels, Trillingsgaard et al.\
\cite[Theorem~5, Eq.~(52)]{stop} find a square-root penalty when stop
signals cannot change later inputs. With variable-length coding and
full output feedback, they balance the information densities of the
two receivers and obtain zero dispersion
\cite[Theorem~10, Eq.~(69)]{full}. This removes the square-root term,
though their achievability bound for mean blocklength~$n$ still allows
an $O(n^{1/3}\ln n)$ remainder. Kostina and Hassibi
\cite[Theorem~3, Eq.~(22)]{kh} project linear dynamics onto selected
modes to bound the directed-information rate needed for a given
long-run quadratic cost. Here we require bounded expected excess cost
over a single run, and we count every bit before the first lock,
including bits spent on rare paths.

Bartroff \cite[Eq.~(2.6)]{bart} trades overshoot against the expected
number of stages in Brownian sampling. For i.i.d.\ arrivals with finite
support, Li, Wang and Zhang \cite[Theorem~1]{air} attain bounded
expected regret by solving $O(\log\log T)$ linear programs over a
horizon of length~$T$. Faizal et al.\ \cite[Theorem~6]{icq} give
high-probability bounds on the number of bits used to quantize
empirical means in best-arm identification.
Counting updates leaves the length of each message unspecified, and a
high-probability guarantee can exclude paths on which a hard bit
budget would bind.

\begin{table}[t]
\caption{What is constrained and what is optimized. A reply in the
last row may depend on the entire paid history.}\label{tab:related}
\centering\small
\begin{tabular}{@{}
  >{\raggedright\arraybackslash}p{.27\linewidth}
  >{\raggedright\arraybackslash}p{.32\linewidth}
  >{\raggedright\arraybackslash}p{.33\linewidth}@{}}
\toprule
Setting & Information available or charged & Performance criterion\\
\midrule
Distributed tests \cite{fm,yw} & Local reports at random times &
Delay at specified error levels\\
Active testing \cite{xf} & One stream sampled per step &
Time to decisions with error control\\
Broadcast \cite{stop,full} & Stop signals or past outputs &
Message size at given mean length\\
Linear control \cite{kh} & Directed information per step &
Long-run quadratic cost\\
Best-arm identification \cite{icq} & Bits per active agent and round &
Identification at fixed confidence\\
Distributed computation \cite{xr} & Local observations and messages
over finite-capacity links & Time to compute a function to given
accuracy and confidence\\
\midrule
\textbf{This work} & \textbf{Worst-case total bits before the first lock} &
\textbf{Bounded expected excess sampling cost}\\
\bottomrule
\end{tabular}
\end{table}

\paragraph{Communication lower bounds.}
Salgia and Zhao \cite[Theorem~5.1]{sz} give dimension-dependent bit
lower bounds for distributed linear bandits under a regret criterion.
Xu and Raginsky \cite[Lemma~1, Theorem~1]{xr} use small ball
probabilities to bound the conditional mutual information needed to
estimate a function, and hence the time needed to compute it over a
network.

Adaptive sampling complicates the task of bounding the probability
of a small error. Even at a fixed time, adaptive holding probabilities
can push the return probability of a martingale walk above the inverse
square-root scale \cite[Theorem~2, Eq.~(4)]{gpz}. In our model the
scheduler also influences the time at which the error is measured.
We therefore compare histories that receive the same replies and bound
how far apart they can be if each must be close to the target at its
own first lock.

\paragraph{Organization.}
Section~\ref{sec:model} introduces the model and states the three
main results. Section~\ref{sec:cost} turns a bound on excess sampling
cost into a bound on the error at the first lock.
Section~\ref{sec:lower} proves the feedback lower bounds by combining
this error bound with the concentration estimates of
Section~\ref{sec:small} to limit how many histories a single reply
string can cover. Section~\ref{sec:upper} constructs
matching protocols, and Section~\ref{sec:multi} treats multiple
optimal allocations. Section~\ref{sec:bet} returns to paired policy
evaluation, with the experiments reported in Section~\ref{sec:exp}.
Section~\ref{sec:end} compares models with the same mean program and
discusses open problems. The appendices contain the interval
calculations and two further proofs.

\paragraph{Conventions and notation.}
Vectors are columns, inequalities hold coordinatewise, $\one$ is the
all-ones vector, and $\unit_a$ is a coordinate vector. Norms are
maximum norms unless a subscript specifies otherwise. We write $\ln$
for the natural logarithm and $\log_2$ for bit counts. Dimensions,
laws, costs, and the budget coefficient stay fixed as
$\ell\to\infty$. Generic constants $C,c'>0$ may change from one
display to the next. They may depend on these fixed data and, in the
constructions, on the chosen bases and coding parameters, but not on
the target, the bit budget, or, for the lower bounds, the protocol. A
subscript marks dependence on a cost or error allowance.
Table~\ref{tab:notation} in Appendix~\ref{app:notation} collects the
notation.

\section{Feedback Before the First Lock}\label{sec:model}
We specify the information available to the scheduler and the cost
of a private reply for scores that lock at a fixed level.
Section~\ref{sec:bet} extends the results to the statistical rule
used in paired evaluation.

\subsection{Observations, locks and charges}
For $n_{\mathrm{met}}$ metrics, let $\Aset$ be a finite set of actions. Each action
$a$ costs $c_a>0$ and has its own sequence $(A_{a,k},Y_{a,k})_{k\ge1}$
of independent, identically distributed pairs with a known, finitely
supported joint law. The sequences are independent across actions,
although the two entries of a pair may be correlated. The evaluator
observes both entries. The scheduler sees the public symbol $A_{a,k}$
but has no direct access to the increment $Y_{a,k}\in\R^{n_{\mathrm{met}}}$. Write
\begin{equation}\label{eq:means}
 \mu_a=\E Y_{a,1},\qquad U=[\mu_a]_{a\in\Aset},\qquad
 \mu_*=\min_{j,a}U_{ja}>0,\qquad c_{\max}=\max_a c_a.
\end{equation}
Individual increments may be negative. In round $t$, the scheduler first
selects $a_t$, then takes the next unused observation from that sequence.
Let $N_a(t)$ count uses through round $t$, $Y(t)=Y_{a_t,N_{a_t}(t)}$,
and $S(t)=\sum_{k=1}^t Y(k)$. Counts and scores start at zero.

\begin{defn}[Admissible protocol]\label{def:protocol}
Metric $j$ locks irrevocably at the first $t$ with $S_j(t)\ge\ell$.
The evaluator may keep accumulating a locked score for accounting.
The run ends as soon as all metrics lock or no action is affordable.
The budget is $H=\floor{C_H\ell}$ with $C_H>c_{\max}/\mu_*$. While
the run is active the scheduler must choose an affordable action.
The sampling cost $T$ is the sum of charges on completion and $H$ on
an incomplete run. Write $\tau$ for the last round and $\tau_j$ for
the lock time of metric $j$. For a metric that remains undecided we
set $\tau_j=\tau$ for accounting purposes, and put $\sigma=\min_j\tau_j$.

Before the first lock, the scheduler has access only to past actions,
charges, public symbols, lock indicators, earlier replies and independent
randomness. The evaluator may also use independent randomness.
Between draws, a public rule specifies whose turn it is to speak.
A binary tree encodes every distinguishable private choice,
including message length, timing, silence and exit. Its depth is at
most $b$ on every path. We count all bits received before choosing
the action on the first locking draw, or through termination if no
metric locks. The lock indicators themselves are free. After the first
lock the scheduler may use all paid observations. Neither party can
reopen past rounds or inspect unused observations.
\end{defn}

\begin{figure}[ht]
\centering
\begin{tikzpicture}[x=1cm,y=1cm,font=\small,>=stealth]
\tikzset{box/.style={draw=black,align=center,line width=.45pt,
  inner sep=4pt,minimum height=1.08cm,text width=3.4cm},
  edge/.style={->,draw=black,line width=.6pt}}
\node[box] (sc) at (0,0) {\textbf{Scheduler}\\select $a_t$};
\node[box] (obs) at (5,0) {\textbf{Sample source}\\charge $c_{a_t}$, draw once};
\node[box] (ev) at (10,0) {\textbf{Evaluator}\\update scores and locks};
\draw[edge] (sc) -- (obs);
\draw[edge] (obs) -- (ev);
\draw[edge] (ev.north) -- (10,1.17) --
  node[above]{Public symbol, charge and lock indicators} (0,1.17) -- (sc.north);
\draw[edge,dashed] (ev.south) -- (10,-1.08) --
  node[below]{Before the first lock, private replies use at most $b$ bits in total}
  (0,-1.08) -- (sc.south);
\node[box] (p) at (0,-2.72) {\textbf{No lock yet}\\public state and replies};
\node[box] (f) at (5,-2.72) {\textbf{First lock}\\release paid history};
\node[box] (e) at (10,-2.72) {\textbf{Final lock}\\stop and pay actual cost};
\draw[edge] (p)--(f);
\draw[edge] (f)--(e);
\end{tikzpicture}
\caption{The observation loop (top) and the information available over
time (bottom). Several metrics may lock together. If the budget runs
out first, the evaluator retains all existing locks and charges $H$.}
\label{fig:protocol}
\end{figure}
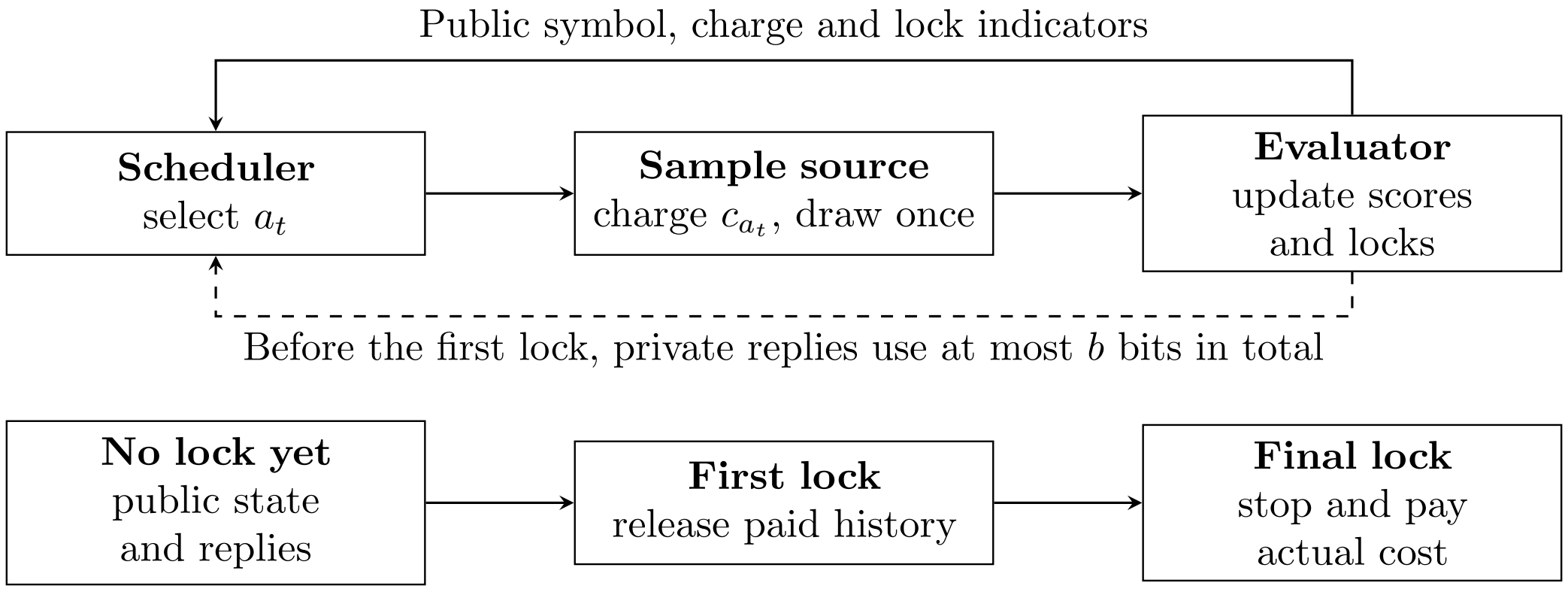

A scheduled reply choosing between the two round types in
Section~\ref{sec:intro} costs one bit. If the evaluator instead
signals when a score is close to its target, the waiting time itself
reveals information. Figure~\ref{fig:protocol} distinguishes private
replies from public lock indicators.

\subsection{Mean allocation and hidden directions}
Write $c=(c_a)_{a\in\Aset}$ and scale the action counts by $\ell$. The cost of meeting the target in
mean is determined by the primal and dual programs
\begin{equation}\label{eq:lp}
 v=\min_{x\ge0,\ Ux\ge\one}c\st x
   =\max_{\lambda\ge0,\ U\st\lambda\le c}\one\st\lambda.
\end{equation}
Positivity in \eqref{eq:means} gives feasibility, positive costs ensure
attainment, and linear programming duality gives equality of the two
values. Let $V_b(\ell)=\inf \E T$ under Definition~\ref{def:protocol},
with $V_\infty$ denoting the corresponding value when the scheduler
observes every paid sample.
For fixed $K$, let $B_K(\ell)$ be the smallest integer $b\ge0$ for
which some protocol has $\E T\le v\ell+K$, or $+\infty$ if none exists.

Suppose first that $U$ is square and invertible, $u=U^{-1}\one>0$
and $\lambda=U^{-\top}c>0$. Every optimal allocation must satisfy
$Ux=\one$, so $u$ is unique. Measuring a sample in units of action counts
gives $Z_{a,k}=U^{-1}Y_{a,k}$ with $\E Z_{a,k}=\unit_a$.

In these coordinates, two outcomes with the same public symbol
can leave the scheduler uncertain about how many more draws it
needs. The following condition allows the time of the first lock
to determine how far to advance along one such direction.

\begin{defn}[Hidden space and absorption]\label{def:ab}
Write $G_a$ for the span of all differences $z-z'$ between positive
probability atoms $(A,z),(A,z')$ of $(A_{a,1},Z_{a,1})$ with the same
public symbol. Set $G=\sum_aG_a$ and $r=\dim G$.
A nonzero $s\in G$ with $s\ge0$ is \emph{absorbable} if, for
$\suppset=\{a:s_a>0\}$, every $a\in \suppset$ satisfies
\begin{equation}\label{eq:abs}
 G_a\subseteq\spn(s),\qquad Z_{a,1,j}=0\ \text{almost surely for }j\notin \suppset.
\end{equation}
Here $Z_{a,k,j}$ is coordinate $j$ of sample $k$ under action $a$.
Let $\chi=1$ if such an $s$ exists and $\chi=0$ otherwise.
\end{defn}

The first condition makes errors transverse to $s$ observable during
the last phase. Under the second, the support is \emph{closed} in
the sense that actions in $\suppset$ never perturb coordinates
outside it. To test \eqref{eq:abs}, enumerate
nonempty supports $\suppset$ and discard each that violates the second
condition. If $\dim\sum_{a\in \suppset}G_a>1$, discard $\suppset$ as well.
If $\dim\sum_{a\in\suppset}G_a=1$, test both signs of a generator
for nonnegativity and exact support. If $\dim\sum_{a\in\suppset}G_a=0$,
maximize $\min_{j\in \suppset}s_j$
over $s\in G$, $s\ge0$, $\one\st s=1$, $s_{\suppset^c}=0$. The admissible
vectors form a compact set, so the maximum is attained whenever this
set is nonempty. Accept only if the optimum exists and is positive.

\begin{mainthm}[Square case]\label{thm:square}
Under Definition~\ref{def:protocol} and the square assumptions above,
every fixed finite $K$ satisfies
$B_K(\ell)\ge (r-\chi)\log_2(\ell)/2-O_K(1)$.
There is a finite model-dependent $K_0$ such that, for each fixed
$K\ge K_0$,
\begin{equation}\label{eq:bits}
 B_K(\ell)=\frac{r-\chi}{2}\log_2\ell+O_K(1).
\end{equation}
If $r=\chi$, zero bits suffice for some fixed allowance.
\end{mainthm}

\begin{example}[Sensitivity to public fluctuations]\label{ex:public}
Take $U=I_2+\one\one\st$ and unit costs. Let $A,\xi$ be independent
symmetric signs, and reveal only $A$. In count coordinates use
\[
 Z_{2,1}=\unit_2+\xi\unit_1/8,\qquad
 Z_{1,1}=\unit_1+\kappa A\unit_2/8,\qquad \kappa\in\{0,1\}.
\]
Both laws have $u=\lambda=\one/3$ and $G=\spn(\unit_1)$.
For $\kappa=0$ finish with action 1. Its duration absorbs the unknown
first coordinate. For $\kappa=1$ each such step perturbs coordinate 2.
Condition~\eqref{eq:abs} fails and the coefficient increases from
zero to $1/2$.
\end{example}

\subsection{Rectangular matrices and unused actions}
An action unused in the optimal mean allocation might still help
correct a fluctuation, so we allow the scheduler to choose from the
entire action set. Suppose \eqref{eq:lp} has a unique primal optimum
$u$ and a strictly positive optimal dual vector. Write
$J=\{a:u_a>0\}$, $p=|J|$, and $\Vsp=\range(U_J)$ for the span of the
active columns.

\begin{mainthm}[Unique allocation]\label{thm:rect}
Under Definition~\ref{def:protocol} and these optimality hypotheses,
$U_J$ has full column rank. Exactly one of the following holds.
\begin{enumerate}
\item[(i)] If $\Prb(Y_{a,1}\notin\Vsp)>0$ for some $a\in J$, then
$V_\infty(\ell)=v\ell+\Theta(\sqrt{\ell})$. A zero-bit policy attains
the same order of excess cost.
\item[(ii)] If $Y_{a,1}\in\Vsp$ almost surely for every $a\in J$, choose
any left inverse $U_J^\dagger$ and set $Z_{a,k}=U_J^\dagger Y_{a,k}$
for $a\in J$. Apply Definition~\ref{def:ab} to these $p$ coordinates
and actions. All bit bounds of Theorem~\ref{thm:square} hold.
\end{enumerate}
\end{mainthm}

Because all left inverses agree on $\Vsp$, the count coordinates in
part (ii) are well defined. Membership in $\Vsp$ concerns the entire
increment, including its public part. For example, a single unit-cost
action with increment $(1+\xi/4,1-\xi/4)\st$ and a public symmetric
sign $\xi$ has hidden dimension zero, yet its only mean direction
cannot correct the imbalance.

For an example of part (ii), use two unit-cost actions with mean
columns $(2,1,3/2)\st$ and $(1,2,3/2)\st$. Let
$Y_{a,1}=U[\unit_a+\xi(\unit_1-\unit_2)/8]$ with a private
symmetric sign. Then $u=(1/3,1/3)\st$ and $\lambda=(2/9)\one$ are
optimal. Tightness and column independence give uniqueness of $u$.
The third score is the average of the first two. The sole hidden
direction has opposite signs, so the coefficient in \eqref{eq:bits}
is $1/2$.

\subsection{Nonunique optimal allocations}
The next model separates the dimension of private noise from the number
of rounds in which it must be incurred. Take two metrics, three unit-cost
actions, an integer target $\ell=n\ge1$ and $H=4n$. Each increment is
$(1+X/8,1-X/8)\st$. For fresh independent symmetric signs
$\varepsilon,\xi$, use
\begin{equation}\label{eq:quarter}
 X_0=\varepsilon,\qquad X_+=4+\xi,\qquad X_-=-4+\xi .
\end{equation}
Only action 0 reveals its sign. The other actions return a constant
public symbol. Each score increases by at least $3/8$. The sum of the
scores increases by two, so $v=1$, $\lambda=\one/2$, and the optimal
allocations are precisely $x_+=x_-=z$, $x_0=1-2z$, $0\le z\le1/2$.

\begin{mainthm}[Cost for every bit budget]\label{thm:quarter}
For \eqref{eq:quarter} there exist constants $0<c_1\le c_2<\infty$
such that for all integers $n\ge1$ and $b\ge0$,
\begin{equation}\label{eq:curve}
 c_1(1+n^{1/4}2^{-b})\ \le\ V_b(n)-n\
 \le\ c_2(1+n^{1/4}2^{-b}).
\end{equation}
Consequently $B_K(n)=\tfrac14\log_2 n+O_K(1)$ for every sufficiently
large fixed $K$.
\end{mainthm}

Action 0 alone avoids hidden noise but leaves a public fluctuation.
To correct it, the scheduler must use actions that introduce private
noise. Minimizing the hidden dimension over optimal allocations would
therefore give the wrong prediction.

\section{Cost-to-Error Reduction at the First Lock}\label{sec:cost}
After the first lock, each draw contributes, at optimal dual prices, to an
already locked metric. Bounding this expenditure controls both the time
between locks and the distance of all scores from the target at the first
lock. Projecting the score error onto the orthogonal complement of the
active mean span separates the two cases of Theorem~\ref{thm:rect}.

\subsection{An identity for stopped scores}
Under the hypotheses of Theorem~\ref{thm:rect}, complementary slackness
gives $Uu=\one$. We may choose an optimal $\lambda>0$ whose reduced costs
$g_a=c_a-\lambda\st\mu_a$ vanish on $J$ and are strictly positive outside
$J$. To see this, reduce every inactive cost by the same small amount,
keeping all costs positive. The optimal vertex retains its value, and
since there are only finitely many vertices, a sufficiently small
reduction leaves all other vertices strictly more expensive. Positive
costs exclude improvement along recession directions. Averaging an optimal
dual vector for the perturbed program with the original strictly positive
one yields the desired prices.

Moreover, if $U_J$ had a nontrivial kernel, small perturbations of $u_J$
in either direction along a kernel vector would preserve positivity, mean
scores, and cost, contradicting uniqueness. This proves the rank claim of
Theorem~\ref{thm:rect}.

Let $\zeta=T-\sum_{t\le\tau}c_{a_t}$ be the final accounting adjustment,
whose absolute value is at most $c_{\max}$. Define the priced overshoot
and post-lock expenditure by
\begin{equation}\label{eq:ow}
 \Ov=\sum_j\lambda_j(S_j(\tau_j)-\ell),\qquad
 \Waste=\sum_{t\le\tau}\sum_{j:\,\tau_j<t}\lambda_j U_{j,a_t}.
\end{equation}
The former includes any deficit on incomplete runs, and the latter has
predictable, nonnegative summands.

\begin{lem}\label{lem:cost}
Set $\Delta=1+(\E T-v\ell)_+$, where $z_+=\max(z,0)$. Uniformly over
admissible protocols,
\begin{align}
 \E T-v\ell&=\E\left[\Ov+\Waste+\zeta+
                      \sum_a g_aN_a(\tau)\right],\label{eq:cost}\\
 \E|\Ov|&\le C,\qquad
 \E\left[\tau-\sigma+\sum_{a\notin J}N_a(\tau)
                +\norm{S(\sigma)-\ell\one}\right]\le C\Delta .
 \label{eq:gap}
\end{align}
\end{lem}
\begin{proof}
Let $\F_t$ be the filtration generated by the independent random tapes and
all complete observations through the current round. Because the scheduler
chooses each action before observing the corresponding increment,
$M(t)=S(t)-UN(t)$ is a bounded-increment martingale, and all stopping
times are bounded by $H/\min_a c_a$ up to rounding. We stop $M_j$ at
$\tau_j$, weight by $\lambda_j$, and sum over $j$. Every remaining term in
$\lambda\st UN(\tau)$ appears in $\Waste$. Using $\one\st\lambda=v$ and
taking expectations gives \eqref{eq:cost}. Pathwise, the right-hand side
also includes $-\sum_j\lambda_j M_j(\tau_j)$.

Any incomplete run makes at least $n_H=\floor{H/c_{\max}}$ draws. Extend
the stopped rule arbitrarily to this deterministic time. On an incomplete
run, the score at $n_H$ of any metric that remains unlocked is below
$\ell$, whereas its cumulative conditional mean is at least
$n_H\mu_*\ge(1+\epsilon)\ell$ for some fixed $\epsilon>0$ and large
$\ell$. Azuma's inequality and a union bound yield an incompletion
probability of $O(\exp(-c'\ell))$. Since the largest step bounds each
actual overshoot and scores on exceptional paths are $O(\ell)$, we obtain
$\E\sum_j|S_j(\tau_j)-\ell|\le C$.

Finally, each round after $\sigma$ through $\tau$ contributes at least
$\mu_*\min_j\lambda_j$ to $\Waste$ and at most $c_{\max}$. Moreover,
every inactive action has strictly positive reduced cost. Together with
\eqref{eq:cost}, this bounds the first two terms in \eqref{eq:gap}. The
last follows because the change in each score between $\sigma$ and its own
stopping time is at most a fixed multiple of $\tau-\sigma$.
\end{proof}

\subsection{Fluctuations outside the active mean span}
Suppose that for some $a\in J$ we have $\Prb(Y_{a,1}\notin\Vsp)>0$. Since
$\mu_a\in\Vsp$, there is a unit vector $q\perp\Vsp$ with
$\Var(q\st Y_{a,1})>0$. Set $Q_\perp=q\st M(\sigma)$. Because $\one$ and
the active mean columns lie in $\Vsp$, \eqref{eq:gap} implies
$\E|Q_\perp|\le C\Delta$. Stopping $M$ at $\sigma$ and using the full
column rank of the active mean matrix yields
\begin{equation}\label{eq:expect}
 U_J\E N_J(\sigma)=\ell\one+O(\Delta),\qquad
 \E N_J(\sigma)=\ell u_J+O(\Delta).
\end{equation}
If $\Delta$ exceeds a sufficiently small fixed multiple of $\ell$, the
lower bound is immediate. Otherwise \eqref{eq:expect} gives
$\E N_a(\sigma)\ge\ell u_a/2$, so martingale isometry yields
$\E Q_\perp^2\ge c'\ell$. Padding the stopped martingale with zero
increments to a deterministic horizon of order $\ell$ and integrating its
sub-Gaussian tail gives $\E Q_\perp^4\le C\ell^2$. By H\"older's
inequality,
\begin{equation}\label{eq:proj}
 C\Delta\ \ge\ \E|Q_\perp|\ \ge\
 \frac{(\E Q_\perp^2)^{3/2}}{(\E Q_\perp^4)^{1/2}}
 \ \ge\ c'\sqrt{\ell}.
\end{equation}

For the upper bound, schedule $\ceil{\ell u_a}$ draws per active
action and stop upon completion. This is feasible for large $\ell$
since $v\le c_{\max}/\mu_*<C_H$. By the variance bound for fixed counts, the
expected sum of positive deficits at the virtual end of this schedule is
$O(\sqrt{\ell})$. Given any history in which an unlocked metric lies $z>0$
below its target, the expected number of further draws until it locks or
sampling ends under any predictable choice of affordable actions is at
most
\begin{equation}\label{eq:chase}
                          (z+C)/\mu_* .
\end{equation}
Indeed, the stopped score is at most $\ell$ plus the step bound, while its
expected gain is at least $\mu_*$ times the expected number of steps.
Continuing with any affordable action, summing \eqref{eq:chase} over
outstanding metrics, and accounting for the bounded final adjustment
proves Theorem~\ref{thm:rect}(i).

\subsection{Reduction to active counts}
Assume now that all active increments lie almost surely in $\Vsp$. Index
the coordinates of $\R^p$ by $J$, define $Z_{a,k}$ as in
Theorem~\ref{thm:rect}(ii) on $J$, and set $Z_{a,k}=0$ elsewhere. For
$a\in J$, write $\Xi_a(k)=\sum_{i\le k}(Z_{a,i}-\unit_a)$. The
count-coordinate score satisfies
\begin{equation}\label{eq:R}
 R(t)=N_J(t)+\sum_{a\in J}\Xi_a(N_a(t)),\qquad
 \E\norm{R(\sigma)-\ell u_J}\le C\Delta.
\end{equation}
Indeed, the discarded score has expected norm at most a constant times the
expected number of inactive draws in \eqref{eq:gap}. Applying
$U_J^\dagger$ to the remainder gives the stated bound without altering
charges, public symbols, or messages.

When $\Delta$ is bounded, \eqref{eq:R} and Doob's $L^2$ maximal inequality
on the linear horizon show that for every $\epsilon>0$ there exists
$C_\epsilon$ such that, with probability at least $1-\epsilon$,
\begin{equation}\label{eq:counts}
 \norm{N_J(\sigma)-\ell u_J}
   +\max_{t\le\tau}\norm{R(t)-N_J(t)}\le C_\epsilon\sqrt{\ell}.
\end{equation}
In particular, each active sequence is sampled linearly many times with
high probability. As long as only active actions have been used,
$S=U_JR$.

\section{Communication Lower Bounds}\label{sec:lower}
At fixed sample counts, binomial concentration controls the private
contribution to a score. Here the scheduler may adapt the counts to that
contribution.

\subsection{Concentration at controlled sample counts}\label{sec:small}
We first bound the concentration of sums at fixed counts by pairing
atoms with the same public symbol. We then relate coordinate variances
to expected action counts and estimate one action's count from the
other sequences alone to bound the probability of reaching a large
target with too few draws.

\subsubsection{Pairs of atoms with a common public symbol}
Choose $k$ linearly independent differences $\disp_1,\ldots,\disp_k$
between pairs of atoms sharing an action and a public symbol, as in
Definition~\ref{def:ab}. Before inspecting the sequences, reserve
$q_0\ge1$ positions for each pair, cycling through pairs that share an
action so the positions are disjoint. At each reserved position, reveal
the public symbol and whether the atom lies in the designated pair. Reveal
its value only if it falls outside the pair. Also reveal all remaining
positions and the independent random tapes.

\begin{lem}[Conditional concentration]\label{lem:pair}
Except on an event of probability at most $C\exp(-c'q_0)$, each pair
retains at least $c'q_0$ choices. Given the revealed data, consider a sum
of count-coordinate increments over positions determined by these data and
including all reserved positions. For any box of radius $z\ge0$ chosen on
the basis of the revealed data, the conditional probability that the sum
falls in the box is at most
\begin{equation}\label{eq:small}
                   C(1+z)^k q_0^{-k/2}.
\end{equation}
\end{lem}
\begin{proof}
For a pair with atom probabilities $p_1,p_2>0$, the number of retained
positions is binomial with parameters $q_0,p_1+p_2$, so a binomial tail
bound gives the claimed exceptional probability. Conditional on the
revealed data, each retained position selects the first atom with
probability $p_1/(p_1+p_2)$, independently across positions. Thus the sum
is a known translation of $\sum_i \disp_i C_i^{\mathrm{pair}}$ with
independent binomial counts.

On the retention event, Stirling's bounds give a maximum point mass of at
most $C/\sqrt{q_0}$ for each count. Applying a left inverse of the matrix
with columns $\disp_i$ confines the count vector to a box containing at
most $C(1+z)^k$ integer points. Finite support yields a constant uniform
over all choices of independent pairs.
\end{proof}

Ignoring public symbols gives a scalar version. A sum of $q_0$ independent
copies of any nonconstant finite-valued real variable lies in an interval
of radius $z$ with probability at most $C(1+z)/\sqrt{q_0}$.

\subsubsection{Variance constraints on sample sizes}
Fix a complete history and continue the protocol with fresh observations
up to a bounded stopping time. The rule may use the entire past, and its
stopping bound may depend on both the rule and the history. Write
$R^\prime,N^\prime$ for the increments of $R,N_J$ in this continuation.
For a target $x\in\R^p$ fixed at the restart, assume
$\E\norm{R^\prime-x}\le K'$. Optional stopping gives
$\E R^\prime_i=\E N^\prime_i$, hence $|\E N^\prime_i-x_i|\le K'$ and
$x_i\ge-K'$.

\begin{lem}[Variance constraint]\label{lem:propagation}
Set $m_i=1+(x_i)_+$. Uniformly over the target, rule, and stopping bound,
\begin{equation}\label{eq:var}
 \Var(Z_{a,1,i})>0\quad\Longrightarrow\quad m_a\le C_{K'}m_i^2
 \qquad(a,i\in J).
\end{equation}
This variance includes publicly visible fluctuations.
\end{lem}
\begin{proof}
Suppose some ratio $m_a/m_i^2$ in \eqref{eq:var} diverges along a sequence
of instances. Pass to a subsequence along which the ordering of the $m_i$
is fixed, each scale is either bounded or diverges, and all ratios
appearing below converge in the extended reals. Proceeding in descending
order of scale, we show that $N^\prime_i/m_i\to1$ in probability for each
diverging scale and rule out the offending ratio.

Let $P_i$ be the largest $m_a$ among actions with $\Var(Z_{a,1,i})>0$, or
one if no such action exists. For the centered error
$Q_i=R^\prime_i-N^\prime_i$, martingale isometry yields
\begin{equation}\label{eq:isometry}
 \E Q_i^2=\sum_{a\in J}\Var(Z_{a,1,i})\,\E N^\prime_a\le C_{K'}P_i.
\end{equation}
If $m_i$ diverges and $P_i=o(m_i^2)$, then \eqref{eq:isometry} and the
terminal error bound give the claimed convergence in probability. If both
scales stay bounded, there is nothing to show for this coordinate.

It remains to exclude the case $P_i\to\infty$ with $m_i/\sqrt{P_i}$
bounded. Every contributing action with $m_a/P_i$ converging to a positive
limit strictly precedes $i$ in the ordering, so the induction hypothesis
gives $N^\prime_a-\floor{m_a}=o_{\Prb}(P_i)$. To replace each such count
by $\floor{m_a}$ in its centered sum, fix a small $\epsilon_0>0$ and apply
the maximal second-moment inequality separately to the forward and
reversed sums over the $\ceil{\epsilon_0P_i}$ terms on each side of
$\floor{m_a}$. The probability of a change exceeding $\epsilon\sqrt{P_i}$
is at most $C\epsilon_0/\epsilon^2+o(1)$, where the last term accounts for
counts outside those windows. Letting the subsequence index tend to
infinity and then sending $\epsilon_0$ to zero justifies the replacement.

The remaining actions contribute $o_{\Prb}(\sqrt{P_i})$ by the individual
terms of \eqref{eq:isometry}. Independence at the deterministic counts and
the central limit theorem yield a nondegenerate normal limit for
$Q_i/\sqrt{P_i}$, since a positive-variance action attains $P_i$. On the
other hand, nonnegativity of $N^\prime_i$ implies
\[
 Q_i/\sqrt{P_i}\le x_i/\sqrt{P_i}+\norm{R^\prime-x}/\sqrt{P_i}.
\]
The first term on the right is bounded above, and the second converges to
zero in probability. This contradicts the unbounded right tail of the
limit even when $m_i$ stays bounded. A divergent ratio in \eqref{eq:var}
would force precisely this excluded case.
\end{proof}

\subsubsection{A bound for small sample counts}
The preceding lemma controls scales in expectation. Comparing two
histories also requires bounding the probability that noise from other
actions fills a large deficit in a coordinate with few draws.

\begin{lem}\label{lem:few}
Under the continuation assumptions of Lemma~\ref{lem:propagation}, let
$\Lambda=\norm{x}$, fix $0<\beta\le1/2$, and set
$k_0=\floor{\Lambda^{\beta/4}}$. If $x_a\ge\Lambda^\beta-1$, there exists
$\nu>0$ such that for all sufficiently large~$\Lambda$,
\begin{equation}\label{eq:few}
 \Prb\{\norm{R^\prime-x}\le K',\ N^\prime_a<k_0\}
      \le C_{K',\beta}\Lambda^{-\nu}.
\end{equation}
\end{lem}
\begin{proof}
Summing $\E N_i^\prime\le x_i+K'$ over the fixed number of active actions
gives an expected total count of $O(\Lambda)$, so Markov's inequality
bounds the probability that this count exceeds $\Lambda^2$ by
$O(1/\Lambda)$. Define $\Xi_j$ on each fresh sequence as in
Section~\ref{sec:cost}, starting at zero. Apply Hoeffding's inequality and
a union bound over all subintervals of the first $\floor{\Lambda^2}$
positions. Except on an event of probability at most $\Lambda^{-10}$,
every centered interval sum of length $l$ has norm at most
$C\sqrt{l\ln\Lambda}$.

On the intersection of these two good events with the event in
\eqref{eq:few}, we have $N^\prime_a<k_0$ and $x_a\ge\Lambda^\beta-1$.
Because the increments are bounded, some action $k\ne a$ with
$\Var(Z_{k,1,a})>0$ must satisfy $N^\prime_k\ge c'\Lambda^\beta$. Fix such
a $k$ and a dyadic range $z\le N^\prime_k<2z$ with
$z\ge c'\Lambda^\beta/2$. Using only the other sequences, choose the
lexicographically first minimizer
\begin{equation}\label{eq:omit}
 \widehat n\in\arg\min_{n\in\{0,\ldots,\floor{\Lambda^2}\}^p}
       \left\lVert n+\sum_{j\ne k}\Xi_j(n_j)-x\right\rVert .
\end{equation}
At $N^\prime$ the objective is at most $K'+C\sqrt{z\ln\Lambda}$, so the
same bound holds at $\widehat n$. Subtracting the two residual vectors and
putting $d_0=\norm{N^\prime-\widehat n}$, we obtain from the interval
bounds
\[
 d_0\le C(\sqrt{z\ln\Lambda}+\sqrt{d_0\ln\Lambda})
      \quad\Longrightarrow\quad d_0\le C'\sqrt{z\ln\Lambda}.
\]
The implication follows by absorbing $d_0/2$ and using the lower bound on
$z$. In particular, $\widehat n_k\ge z/2$ for sufficiently large targets.
Replacing the centered sums by their values at $\widehat n$ shifts their
sum by $O(z^{1/4}(\ln\Lambda)^{3/4})$. In coordinate $a$, we retain the
actual count $N^\prime_a<k_0\le Cz^{1/4}$. Substitution into
$R_a^\prime=N_a^\prime+\sum_j\Xi_{j,a}(N^\prime_j)$ yields the necessary
condition
\begin{equation}\label{eq:window}
 \left|\Xi_{k,a}(\widehat n_k)-
       \left[x_a-\sum_{j\ne k}\Xi_{j,a}(\widehat n_j)\right]\right|
       \le Cz^{1/4}(\ln\Lambda)^{3/4}.
\end{equation}
Both the index and the bracketed center in \eqref{eq:window} are
determined by the sequences other than $k$. We now drop the restrictions
on the actual count and on the interval deviations. Whenever
$\widehat n_k\ge z/2$, the scalar estimate following Lemma~\ref{lem:pair}
bounds the conditional probability of \eqref{eq:window} given the other
sequences by $Cz^{-1/4}(\ln\Lambda)^{3/4}$. Summing over all dyadic ranges
and the finitely many actions, then adding back the two exceptional
probabilities, gives
$O_{K',\beta}(\Lambda^{-\beta/4}(\ln\Lambda)^{3/4}+\Lambda^{-1})$, so
$\nu=\beta/8$ suffices in \eqref{eq:few}.
\end{proof}

\subsection{Histories with a common reply string}
Once the public symbols, random tapes, and replies are fixed, the
scheduler follows a single action sequence until the first lock.
Counting possible first-lock times therefore costs a factor of order
$\sqrt\ell$. To recover that factor when
$\chi=0$, we compare two histories sharing the same replies. If their
scores are far apart, the later path must have an appreciable probability
of closing the gap without further replies. Lemmas~\ref{lem:propagation}
and~\ref{lem:few} constrain the actions it can use and the private
variation they introduce.

\subsubsection{Fixed replies and retention of typical histories}
Fix any protocol with $\E T\le v\ell+K$. Choose a constant satisfying
$2\alpha<\min_{a\in J}u_a$ and $\alpha>0$. Within the first
$\floor{\alpha\ell}$ positions of each active sequence, reserve disjoint
positions for a basis of $G$ as in Lemma~\ref{lem:pair}, with linearly
many positions per pair. By \eqref{eq:gap}, \eqref{eq:R},
\eqref{eq:counts}, and that lemma, we can choose the constants so that the
following events hold simultaneously with arbitrarily high fixed
probability. There is an actual first lock, all active counts by then are
at least $2\alpha\ell$, every pair retains linearly many choices, and
\begin{equation}\label{eq:typ}
 \mathrm{Err}_\sigma:=\norm{R(\sigma)-\ell u_J}\le K_1,\qquad
 \left|\sigma-\ell\sum_{a\in J}u_a\right|\le K_1\sqrt{\ell}.
\end{equation}
The second bound uses the tightness of the total inactive count. We choose
the constants before increasing $\ell$.

Fix the public sequences, independent tapes, and a binary string of length
at most $b$. Simulate the scheduler with all lock indicators unset,
supplying the prescribed replies as needed. If more bits are requested,
only the matching prefix applies. At each fixed time in this simulation
the action counts are determined, and any actual run agrees through its
first locking draw with the simulation for its own reply string.

Among the times allowed by \eqref{eq:typ}, consider only those by which
all reserved positions have been used. Dropping the requirement that the
evaluator actually send the prescribed bits can only enlarge the event.
Applying \eqref{eq:small} after revealing the remaining data in
Lemma~\ref{lem:pair} and summing over at most $2^{b+1}$ strings and
$O(\sqrt{\ell})$ times gives
\begin{equation}\label{eq:weak}
                    1/2\le C_K 2^b\ell^{(1-r)/2}.
\end{equation}
This proves the lower bound for $\chi=1$, while for $r=0$ nonnegativity
suffices. For the rest of this section, assume $r\ge1$ and $\chi=0$.

For every actual prefix, let $\F_t$ include both parties' random tapes and
all observations through draw $t$, before the next replies. Freeze this
filtration after termination. Because the horizon and observation sets are
finite, for almost every fixed pair of tapes the unused observations
follow the original product law simultaneously at every reachable prefix.
Choose $K_2\ge K_1$ large enough that
\begin{equation}\label{eq:retain}
 \Good=\{\sup_t\E[\mathrm{Err}_\sigma\mid\F_t]\le K_2\}
              \quad\text{satisfies}\quad \Prb(\Good)\ge0.9 .
\end{equation}
Indeed, \eqref{eq:R} and Doob's maximal inequality bound the probability
of the complement by $C_K/K_2$. Intersecting $\Good$ with the typical
events above and partitioning by the exact number $i$ of bits charged
under Definition~\ref{def:protocol} gives events $\mathrm{Typ}_i$ of total
probability at least $0.7$.

Set $\delta_j=c_0/(j+1)^2$ with $\sum_{j\ge0}\delta_j<0.2$. For each $i$,
let $\tau_i^{\mathrm{cut}}$ be the first prefix at which
$\Prb(\mathrm{Typ}_i\mid\F_t)<\delta_{b-i}$, taking
$\tau_i^{\mathrm{cut}}=\infty$ if there is none. Discard from
$\mathrm{Typ}_i$ the paths with $\tau_i^{\mathrm{cut}}<\infty$. Their
total mass is
\[
 \sum_t \E\!\left[\one_{\{\tau_i^{\mathrm{cut}}=t\}}\Prb(\mathrm{Typ}_i\mid\F_t)\right]
 \le \delta_{b-i}.
\]
This leaves total probability at least $1/2$. At every prefix of a
retained path, the lower bound refers to the original event
$\mathrm{Typ}_i$ before any paths were discarded.

\subsubsection{The target induced by two histories}
Fix the public sequences, the tapes, and a string of length $i$. On the
simulated branch with no lock, let $t_0$ be the first time all active
counts are at least $\floor{\alpha\ell}$. If there is no such time, the
string cannot match a retained path. Fix also all inactive sequences and,
for each $a\in J$, the observations at positions strictly beyond its
simulated count $N_a(t_0)$. Two compatible retained paths take the same
actions through the earlier first lock, say at time $t$. Their increments
agree after $t_0$ through that draw, whereas through $t_0$ their active
observations can differ only within a common public symbol. Hence
\begin{equation}\label{eq:x}
 x=R_{\mathrm{early}}(t_0)-R_{\mathrm{late}}(t_0)
  =R_{\mathrm{early}}(t)-R_{\mathrm{late}}(t)\in G.
\end{equation}
Simultaneous first locks imply $\norm{x}\le2K_2$. Otherwise, the later
path has also used all $i$ bits before draw $t$, since the histories seen
by the scheduler just before that draw agree.

Retaining only the later path's actual full prefix at $t$, generate a
fresh continuation under the original protocol, no longer fixing the
observations or the prescribed replies beyond that prefix. Set
$R^\prime=R(\sigma_{\mathrm{new}})-R(t)$, where $\sigma_{\mathrm{new}}$ is
the new first lock or termination. Writing $\E_t,\Prb_t$ for this
continuation law, we obtain
\begin{equation}\label{eq:restart}
       \E_t\norm{R^\prime-x}\le2K_2,\qquad
       \Prb_t(\mathrm{Typ}_i)\ge\delta_{b-i}.
\end{equation}
For the first bound, $R^\prime-x$ equals the new endpoint minus the
earlier one. The later prefix satisfies \eqref{eq:retain}, and the earlier
endpoint satisfies \eqref{eq:typ}. The second bound holds because the
later path survived the deletion step at every prefix.

In the case of distinct lock times, the continuation on the original event
$\mathrm{Typ}_i$ uses no further replies, satisfies $\Good$, and ends
within $2K_2$ of $x$ in increment coordinates. Although the comparison
with the earlier path determines the prefix, the uniform prefix bounds let
us evaluate the continuation law without conditioning it on that
comparison.

\subsection{Large differences and continuations without replies}
We claim that for all sufficiently large $\Lambda=\norm{x}$, the
probability $\Prb_t(\mathrm{Typ}_i)$ in \eqref{eq:restart} is at most
$C_K\Lambda^{-\nu}$ for some $\nu>0$ depending on the fixed model.

\paragraph{Finding a closed support.}
Take $m_a=1+(x_a)_+$ from Lemma~\ref{lem:propagation}. Since
$x_a\ge-2K_2$, the largest $m_a$ equals $1+\Lambda$ for large $\Lambda$
and thus exceeds the upper endpoint of every interval below. Hence at
least one of the $p$ disjoint open intervals
$(\Lambda^{\beta/4},\Lambda^\beta)$, with $\beta=4^{-j}/2$ for $0\le j<p$,
contains no $m_a$. For that choice put
\begin{equation}\label{eq:large}
 \suppset=\{a:m_a\ge\Lambda^\beta\},\qquad k_0=\floor{\Lambda^{\beta/4}} .
\end{equation}
The resulting support is nonempty. If $a\in \suppset$, $j\notin \suppset$,
and $\Var(Z_{a,1,j})>0$, then the upper bound on the scale outside the
support and \eqref{eq:var} yield $\Lambda^\beta\le C_K\Lambda^{\beta/2}$,
a contradiction for sufficiently large targets. Since the mean in
coordinate $j$ is zero, all increments of actions in $\suppset$ vanish
almost surely outside $\suppset$.

Consider the projection of $G$ onto the coordinates outside $\suppset$.
Restricting it to the orthogonal complement of its kernel in $G$ gives a
bounded inverse on its image, uniformly over the finitely many supports.
Because $x\in G$ and $\norm{x_{\suppset^c}}=O(k_0)$, some $s\in G$
supported in $\suppset$ satisfies $\norm{x-s}\le Ck_0$. On $\suppset$ we
have $x_a\ge\Lambda^\beta-1$, so $s$ is strictly positive there for
sufficiently large targets. If $G_{\suppset}:=\sum_{a\in \suppset}G_a$
were zero, $s$ would satisfy \eqref{eq:abs}, contrary to $\chi=0$. Thus
$\dim G_{\suppset}\ge1$.

\paragraph{Comparing successful continuations.}
By Lemma~\ref{lem:few} and a union bound over $\suppset$, we may restrict
attention to successes in $\mathrm{Typ}_i$ that use each action in
$\suppset$ at least $k_0$ times, at a probability cost of
$C_K\Lambda^{-\nu}$. Choose $k=\min(2,\dim G_{\suppset})$ linearly
independent same-symbol differences from actions in this support. Reserve
$\floor{k_0/2}$ positions per pair among the first $k_0$ draws of its
action, using disjoint sets if two pairs share an action.

Fix the future public sequences and follow the branch with no locks and no
new replies, ending the matching prefix if another bit is requested.
Reveal all data except the within-pair choices as in Lemma~\ref{lem:pair}.
Under the fresh law, a shortage of retained choices has probability
exponentially small in $k_0$.

For each atom pair, count the retained positions at which the first
atom occurs. Call the resulting vector of counts \emph{feasible} if
at least one ordering yields a success in the restricted event. Take
two feasible vectors and a witnessing ordering for each. By the earlier
first lock, both paths have used all reserved positions. At that draw
the difference $y$ in their count-coordinate scores $R$, earlier minus
later, is the linear combination of the selected atom differences
weighted by the differences in counts.

Simultaneous first locks imply $\norm{y}\le2K_2$. Otherwise, restart from
the later path's actual full prefix at that draw, again releasing the
unused observations. Combining $\Good$, which holds on $\mathrm{Typ}_i$,
with the earlier endpoint bound gives an expected terminal error of at
most $2K_2$ for target $y$. Since the expected future gain in each
coordinate equals the expected count of its action, in both cases
\begin{equation}\label{eq:order}
                         y_j\ge-2K_2\qquad(j\in J).
\end{equation}
When the locks are not simultaneous, Lemma~\ref{lem:propagation} also
applies to $y$. The fixed simulation determines which count vectors we
compare, whereas the second restart follows the original protocol and
allows further replies.

\paragraph{Counting feasible vectors.}
We bound the probability of all feasible vectors by summing their full
conditional binomial masses. One witnessing ordering places a vector's
entire mass in this sum.

For $k=2$, restrict each count to within $k_0^{0.6}$ of its conditional
mean at a probability cost of at most $C\exp(-c'k_0^{0.2})$. Group the
linear combinations by the integer part of their coordinate sum, giving
$O(k_0^{0.6})$ bins. For any two feasible vectors in one bin,
$|\sum_j y_j|\le1$, so \eqref{eq:order} yields $\norm{y}\le1+2pK_2$.
By linear independence, each bin contains only a bounded number of
feasible pairs of integer counts. Each count pair has probability at
most $C/k_0$, so summing over bins gives a total probability of at most
$C_K k_0^{-0.4}$ apart from the tails.

For $k=1$, write $G_{\suppset}=\spn(\disp_*)$. If the diameter of the
feasible counts were not uniformly bounded, passing to a subsequence would
fix $\suppset$, the atom pair, and the sign so that $y=z \disp_*$ with
$z\to+\infty$. Dividing \eqref{eq:order} by the positive coefficient and
taking the limit gives $\disp_*\ge0$. By closure, its positive support
$\suppset'$ lies in $\suppset$. For sufficiently large coefficients the
locks cannot be simultaneous. For any $a\in \suppset'$ and
$j\notin \suppset'$, the difference grows without bound in the former
coordinate and vanishes in the latter. Hence positive variance in
coordinate $j$ would force $1+z \disp_{*,a}\le C_K$ by \eqref{eq:var}, a
contradiction. Thus $\suppset'$ is closed under all fluctuations, and
$G_a\subseteq\spn(\disp_*)$ there. The resulting absorbable direction
contradicts $\chi=0$. Consequently, only a bounded number of counts are
feasible, and their total probability is $O_K(k_0^{-1/2})$.

The two counting bounds yield exponents $\beta/10$ and $\beta/8$ for
$\Lambda^{-1}$, respectively, while Lemma~\ref{lem:few} permits $\beta/8$.
Since $\beta\ge4^{-(p-1)}/2$, the smaller exponent is at least
$4^{-(p-1)}/20$. Thus $1/32<1/20$ allows us to take $\nu=4^{-(p-1)}/32$
after restoring the exceptions. Because there are only finitely many
supports and atom pairs, for fixed $p$ this exponent is uniform in the
protocol, target, and bit budget.

\subsection{Summation over reply lengths}
Combining the preceding bound with \eqref{eq:restart} yields
$\delta_{b-i}\le C_K\Lambda^{-\nu}$ for large $\Lambda$. For fixed public
sequences, tapes, reply string, and observations beyond $t_0$, the
possible values of $R(t_0)$ on compatible retained paths therefore have
diameter at most $C_K(1+b-i)^{2/\nu}$.

Returning to the original law, reveal all data except the $r$ sets of
within-pair choices reserved before $t_0$ and enumerate their finitely
many assignments. Whenever at least one assignment is feasible, center a
box at the lexicographically first feasible endpoint and use the diameter
bound as its radius. The retained paths have total probability at least
one half and retain linearly many choices per pair. Applying
\eqref{eq:small} and summing over all strings of each length gives
\begin{equation}\label{eq:strong}
 \tfrac12\le C_K\ell^{-r/2}\sum_{i=0}^b 2^i(1+b-i)^{2r/\nu}
          \le C'_K\ell^{-r/2}2^b.
\end{equation}
The series $\sum_{j\ge0}2^{-j}(1+j)^{2r/\nu}$ converges for fixed
dimension, so the constant in \eqref{eq:strong} is independent of $b$.
Together with \eqref{eq:weak} and nonnegativity in the zero-dimensional
case, this proves the lower bounds in Theorems~\ref{thm:square}
and~\ref{thm:rect}(ii).

\section{Matching Feedback Protocols}\label{sec:upper}
Public observations let the scheduler predict part of the remaining
allocation. The evaluator sends a coarse estimate of the private part
and refines it after each of a sequence of successively shorter
blocks. The leading terms in the packet lengths then telescope.
When a direction is absorbable, we leave a deficit along it, let the
first lock determine how far to advance, and control the transverse
error at that random time.

Take $L=\ell$ for direct scores. A fixed increase in $L$ will account
for the mixture weights in Section~\ref{sec:bet}. It suffices to treat
large $\ell$, since below any fixed threshold a zero-bit policy costs
at most $H$, which can be absorbed into $K_0$ in
Theorem~\ref{thm:square}.

Both protocols use only active actions while the remaining balance
covers $c_{\max}$. Once it drops below $c_{\max}$, they cancel messages
and play the cheapest affordable action among all actions until
termination. If an unfinished run triggers this rule, some metric
remains unlocked after $n_H=\floor{H/c_{\max}}$ draws, since fewer
draws leave at least $c_{\max}$ unspent. By the Azuma bound in the
proof of Lemma~\ref{lem:cost}, this event has probability
$O(\exp(-c'\ell))$. Even charging the full budget changes expectations
by $o(1)$, so we may extend the planned paths virtually to bound
deviations. In the actual run, the evaluator checks locks after each
draw, cancelling messages at the first lock and stopping at the final
lock.

\subsection{Public and private components of the error}
Let $\widehat R(t)$ accumulate $\E[Z_{a,k}\mid A_{a,k}]$ in place of
each realized $Z_{a,k}$, and let the ideal cumulative count target
$X_*$ satisfy
\begin{equation}\label{eq:ideal}
 X_*=Lu_J-(R-N_J),\qquad L\one-S=U_J(X_*-N_J).
\end{equation}
Pick a basis matrix $F$ of $G$ scaled to have maximum absolute row sum
at most one, and decompose the target as
\begin{equation}\label{eq:predictor}
 P=Lu_J+N_J-\widehat R,\qquad F\eta=\widehat R-R,\qquad X_*=P+F\eta .
\end{equation}
Since the residual lies in $G$ for each public symbol, a fixed left
inverse recovers $\eta$. Both $P-Lu_J$ and $\eta$ are bounded-increment
martingales (averaging the public conditional mean yields $\unit_a$,
and the hidden residual is centered given the symbol). The scheduler
observes $P$ and needs information only about $\eta$.

\paragraph{Packet conventions.}
Fix $\alpha_0>0$, an integer offset $j_0$, and an integer
$k_{\min}\ge2$. Algorithm~\ref{alg:rec} specifies a cumulative count
vector for each packet, reached by drawing in increasing action order.
A public exit depends only on public data and decoded messages, while a
private overflow consumes the entire packet including its reserved
code. For an empty hidden vector, use the empty reconstruction and
$\omega=1$ with zero bits sent.

Once the direct protocol completes its packets or exits, the scheduler
may select any active action using public observations and decoded
replies until the first lock. Thereafter it may use all paid
observations. This covers both a fixed action and the estimated-score
rule of Section~\ref{sec:exp}. The budget rule takes precedence
throughout.

\begin{algorithm}[ht]
\caption{Recursive correction of cumulative counts}\label{alg:rec}
\small\setcounter{instruction}{0}
\step{Initialize the counts at
$\floor{[L-\min(L-1,\alpha_0L^{0.6})]u_J}$ by sampling.
If infeasible, exit.}
\step{Set $k_1=\max(2,\floor{0.1\log_2 L}+j_0)$, $n_1=2^{k_1}$,
$w=\sqrt L/n_1$.}
\step{For each $z_i=\eta_i/\sqrt L$, send the sign (positive at zero)
and the $k_1$-bit index $j_i=\floor{n_1|z_i|/(1+|z_i|)}$.}
\step{Read the entire packet. Set $\omega=\max_i[n_1/(n_1-j_i)]^2$.
If any $j_i=n_1-1$ or $\omega>64L^{0.05}$, exit with zero reconstruction.}
\step{Decode $\widehat\eta_i$ as the signed midpoint of
$[j_i/(n_1-j_i),(j_i+1)/(n_1-j_i-1)]$ times $\sqrt L$.}
\step{\textbf{While} $w>1/4$ and no metric has locked, do the following.}
\step[1]{Save $P_0=P$ and set
$q_*=\floor{P_0+F\widehat\eta-4\omega w\one}$.}
\step[1]{Exit publicly if any count would decrease, no draw would be
made, or the block would exceed the remaining budget. Otherwise sample
to $q_*$.}
\step[1]{If $\norm{P-P_0}>\omega w^{0.9}$, exit publicly. Set
$k(w)=\max(k_{\min},\ceil{(\log_2 w)/4})$.}
\step[1]{Encode each $\eta_i-\widehat\eta_i$ in $k(w)$ bits using
$2^{k(w)}-1$ equal cells on $[-\omega(w+w^{0.9}),\omega(w+w^{0.9})]$
and one overflow code. Read all coordinates before acting on an overflow.}
\step[1]{On overflow exit. Otherwise add the decoded cell midpoints to
$\widehat\eta$ and set $w\gets(w+w^{0.9})/(2^{k(w)}-1)$.}
\step{Continue sampling under the prescribed finishing rule.}
\end{algorithm}

Include both outer endpoints and assign each interior boundary to the
cell on its right. Since the initial interval has half-width
$n_1/[2(n_1-j_i)(n_1-j_i-1)]\le[n_1/(n_1-j_i)]^2/n_1$, the first
successful decoding satisfies
\begin{equation}\label{eq:omega}
 \norm{\eta-\widehat\eta}\le\omega w,\qquad
 \omega\le(1+\norm{\eta}/\sqrt L)^2 .
\end{equation}
The cell width ensures that the first inequality persists at the new
scale after every successful refinement. Below scale one, each
transmitted coordinate still uses at least $k_{\min}$ bits.

\subsection{Bit count and expected cost of recursive correction}
We analyze the direct protocol first. The same block-length and
deviation bounds will carry over to projected coordinates.

\paragraph{Pathwise bit count.}
For $w>1/4$, put $w'=(w+w^{0.9})/(2^{k(w)}-1)$. Since
$w'/w\le(1+4^{0.1})/3<0.72$ and $w'\ge c'w^{0.75}$, the final scale of
an uninterrupted run stays bounded away from zero for large $L$. To sum
the packet lengths, write
\begin{equation}\label{eq:bitsum}
 k(w)=\log_2(w/w')+\log_2(1+w^{-0.1})-\log_2(1-2^{-k(w)}).
\end{equation}
The last two terms are bounded above by $Cw^{-0.1}$ and $Cw^{-0.25}$,
respectively. Summing backwards from the final scale yields convergent
geometric bounds. Including the initial $k_1+1$ bits, each coordinate
uses at most $\log_2\sqrt L+O(1)$ bits, accounting for all overflow
signals (exits and locks only remove suffixes).

\paragraph{Feasibility at large scale.}
Over a virtual horizon of $O(L)$ draws, a maximal bounded-increment
inequality keeps the centered sums and both martingales in
\eqref{eq:predictor} within $L^{0.525}$ of their starting values,
except on an event of probability $C\exp(-c'L^{0.05})$ that we charge
in full. For any individual block starting at a given history, we bound
deviations by running its scheduled draws virtually to the end, without
conditioning on future adherence to the bound or on the absence of a
lock.

Throughout initialization, each metric's mean score deficit is at least
$\alpha_0 L^{0.6}$ for large $L$. Outside the exceptional event, the
bound on the initial hidden error keeps the code out of the unbounded
cell and, by \eqref{eq:omega}, keeps $\omega$ below the cap. Because
the second inequality in \eqref{eq:omega} follows from the index alone
and holds even on exit at step~4, the second-moment bound at the
initial packet gives $\E\omega=O(1)$, with $\omega=1$ if the packet is
never sent. Reaching the first target then requires
$\alpha_0 u_a L^{0.6}+o(L^{0.6})$ additional draws per active action.

Fix a sufficiently large constant $w_0$. For $w>w_0$, call a block
\emph{regular} if throughout it each of $P$ and $\eta$ moves by at most
$\omega w^{0.9}$ in norm from its starting value. Each decoded midpoint
lies in the encoding interval, so the update to $\widehat\eta$ has norm
at most $\omega(w+w^{0.9})$. Combining this with the change in $P$
shows that $P+F\widehat\eta$ moves by at most $\omega(w+2w^{0.9})$
between packets. Since $w'/w=O(w^{-1/4})$, we may choose $w_0$ so that
for all $w>w_0$,
\[
 4(w-w')>w+2w^{0.9}+1,\qquad 3w>2w^{0.9}.
\]
The first inequality absorbs rounding and ensures that each new target
strictly increases the counts. The planned cost is at most $vL+o(L)$,
leaving linear slack. At the start of the block every coordinate of
$X_*$ exceeds the scheduled count by at least $3\omega w$, while $X_*$
moves by at most $2\omega w^{0.9}$ during the block. Thus the second
inequality and positivity of $U_J$ in \eqref{eq:ideal} rule out a first
lock.

\paragraph{First deviation and short final blocks.}
Consider a history in which all prior blocks were regular and
deviations through initialization stayed within $L^{0.525}$. The first
block has length at most $CL^{0.6}$ and initial scale of order
$L^{0.4}$, so a maximal deviation bound shows that the probability of
an irregular first block is at most $C\exp(-c'L^{0.12})$ (since
$2(0.4)(0.9)-0.6=0.12$). For any subsequent block, the preceding scale
$y$ bounds the length by $C\omega y$, and $w\ge c'y^{0.75}$ yields
\begin{equation}\label{eq:bad}
 \Prb\{\text{irregular block}\mid\text{starting history}\}
 \le C\exp(-c'\omega w^{1.8}/y)
 \le C\exp(-c''\omega y^{0.35}).
\end{equation}
We charge the full budget for a failure during initialization or the
first block. If the first deviation occurs in a later block, the
initial deficits and bounded steps over that block leave deficits of at
most $C\omega y$, and the reserve argument precludes a first lock
strictly before the deviation. The first draw at which $P$ or $\eta$
moves more than $\omega w^{0.9}$ from its value at the start of the
block is a stopping time for the complete observations. At that draw we
know which block contains the deviation, so \eqref{eq:chase} bounds the
conditional expectation of $\tau-\sigma$ by $C(1+\omega y)$.
Given the starting history, the probability of a first deviation in
this block is at most the right-hand side of \eqref{eq:bad}. The
product of the bound in \eqref{eq:bad} and $C(1+\omega y)$ is at most
$C'\exp(-c'''\,y^{0.35})$ for $\omega\ge1$ and $y\ge1$. These terms sum
to a constant because the scales grow geometrically in reverse order.
If regular blocks reach $w\le w_0$, the preceding scale is also
bounded, leaving deficits of order $\omega$. We apply \eqref{eq:chase}
at the end of the last regular block with $w>w_0$ to cover all
remaining draws, including those in smaller blocks. Using
$\E\omega=O(1)$ then gives $\E(\tau-\sigma)=O(1)$, hence
$\E T\le v\ell+O(1)$ by \eqref{eq:cost}.

\subsection{Correction transverse to an absorbable direction}
Suppose \eqref{eq:abs} holds. Normalize $\one\st s=1$ and choose an
anchor $i\in \suppset$. Define
\[
 (\Pi z)_j=z_j-(s_j/s_i)z_i,\quad j\ne i.
\]
The kernel is $\spn(s)\subseteq G$, so $\dim\Pi G=r-1$.
Algorithm~\ref{alg:proj} brings $\Pi(R-Lu_J)$ within bounded expected
distance of zero and then corrects new transverse fluctuations using
public symbols alone.

\begin{algorithm}[ht]
\caption{Projected correction with a public final phase}\label{alg:proj}
\small\setcounter{instruction}{0}
\step{Draw the anchor first, then the other active actions, to reach
$n_i=\floor{Lu_i-s_iL^{0.7}}$ and
$n_j=\floor{Lu_j-s_jL^{0.7}-L^{0.6}}$ for $j\ne i$.
If infeasible, use the direct finishing rule.}
\step{Hold $N_i=n_i$ during correction. For $j\ne i$ set
$\psi_j=Lu_j+(s_j/s_i)(n_i-Lu_i)$. Choose a scaled basis $F_\Pi$
of $\Pi G$.}
\step{Use $P_\Pi=\psi-\Pi(\widehat R-N_J)$ and
$F_\Pi\eta_\Pi=\Pi(\widehat R-R)$ in place of $P,F\eta$.
Apply the packet steps of Algorithm~\ref{alg:rec} to the nonanchor
counts without repeating initialization. Skip correction if $p=1$.}
\step{Before starting each block, reject its target publicly if any
coordinate exceeds $\psi_j+2L^{0.6}$. On rejection, exit or completion
of correction, start the final phase unless a lock has already occurred.}
\step{Reset the transverse sum $\mathrm{Bal}=0$. Until the first lock,
choose an action minimizing $\mathrm{Bal}_j$ over $j\in \suppset$, breaking ties
by index. After the draw add $(I_p-s\one\st)Z_{a,k}$ to $\mathrm{Bal}$
using the public symbol.}
\step{At the first lock cancel all packets and finish with any active
action. Enforce the budget rule throughout.}
\end{algorithm}

While the anchor is fixed, direct substitution gives
\begin{equation}\label{eq:anchor}
 \Pi(R-Lu_J)=N_{J\setminus\{i\}}-X_\Pi,\qquad
 X_\Pi=\psi-\Pi(R-N_J)=P_\Pi+F_\Pi\eta_\Pi .
\end{equation}
Rounding yields nominal reserves $\psi_j-n_j=L^{0.6}+O(1)$ for
$j\ne i$. The projected martingales have bounded increments, so under
the same maximal deviation bound the actual reserves satisfy
\[
 X_{\Pi,j}-n_j=\psi_j-n_j-[\Pi(R-N_J)]_j
              =L^{0.6}+O(L^{0.525}).
\]
Before the final phase, the cap ensures
$L\one-U_J N_J\ge L^{0.7}U_Js-O(L^{0.6})\one$ at every prefix. Since
$U_Js>0$, the maximal inequality bounds the early-lock probability by
$C\exp(-c'L^{0.4})$. Let $t_*$ denote entry to the final phase, setting
$t_*=\sigma$ and $\mathrm{Bal}(\sigma)=0$ if there is no entry. For
large $L$, initialization is feasible, and charging the full budget for
early locks or budget fallback costs $o(1)$ in expectation.

On regular large blocks the center stays within $O(L^{0.525})$ of
$\psi$ outside the global exceptional set, and the same reserve
argument yields increasing targets below the cap. At the first
irregular block after scale $y$, the transverse error is at most
$C\omega y$ even if the block finishes. If the public predictor
$P_\Pi$ passes the deviation check in step~9 of
Algorithm~\ref{alg:rec} and no coordinate overflows in step~10,
decoding restores the error bound. Whenever a subsequent block
proceeds, the bounds on the change in $P_\Pi$ and on the decoded
correction, together with the decrease in reserve, limit its length
to $C(\omega w+1)$, where $w$ is the preceding scale. Since $w>1/4$ and
$\omega\ge1$ give $1<4\omega w$, geometric decay bounds the total
additional length by $O(\omega y)$ even after the first deviation.
We weight each probability in \eqref{eq:bad} by this bound on the
transverse error because projection removes the common reserve of order
$L^{0.7}$. Adding $o(1)$ from the initial exceptions and $O(\E\omega)$
from small blocks reached through regular blocks, we obtain
\begin{equation}\label{eq:projerror}
                    \E\norm{\Pi(R(t_*)-Lu_J)}\le C .
\end{equation}

\subsection{Transverse error at the random first lock}\label{sec:bal}
In the final phase write $R_{\mathrm{tail}}(t)=R(t)-R(t_*)$, so that
$\mathrm{Bal}=(I_p-s\one\st)R_{\mathrm{tail}}$ is supported on
$\suppset$. By \eqref{eq:abs}, $I_p-s\one\st$ annihilates every hidden
difference of the chosen actions, allowing $\mathrm{Bal}$ in
Algorithm~\ref{alg:proj} to be updated from public symbols alone. If
$\suppset$ is a singleton then $\mathrm{Bal}=0$. Otherwise its entries
sum to zero, and the minimizing rule gives
\begin{equation}\label{eq:pull}
 \mathrm{Bal}\st\E[\mathrm{Bal}(t+1)-\mathrm{Bal}(t)\mid\F_t]
  =\min_{j\in \suppset}\mathrm{Bal}_j-s\st\mathrm{Bal}
  \le -c'\norm{\mathrm{Bal}}_2 ,
\end{equation}
where $\mathrm{Bal}=\mathrm{Bal}(t)$. Indeed, the gap between the
weighted mean and the minimum is at least $\min_{i\in \suppset}s_i$
times the coordinate range. For a zero-sum vector the range is at least
$\norm{\mathrm{Bal}}_2/\sqrt{|\suppset|}$. Bounded steps then give
radial drift at most $-c'/2$ outside a fixed ball, where Taylor
expansion bounds the conditional expected growth factor of
$\exp(\vartheta\norm{\mathrm{Bal}}_2)$ by
$1-\vartheta c'/2+O(\vartheta^2)\le\varrho<1$ for fixed small
$\vartheta>0$.

To bound the transverse error at $\sigma$, extend the final rule
virtually and suppose $\norm{\mathrm{Bal}(\sigma)}_2>z$ with $z$
exceeding the ball radius. At the last visit to the ball, say $k$ steps
before the first lock, bounded increments place $\max_j S_j$ in the
band $[L-Ck,L]$. If $j_t$ maximizes the current scores, the next
maximum is at least $S_{j_t}(t+1)$, whose conditional mean exceeds the
current maximum by at least $\mu_*$. Condition on the history at first
entry into this band. Returning to it $l$ steps later restricts the
increase of the maximum to at most $Ck$ while the sum of its
conditional mean increments is at least $\mu_*l$. For $l>C'(k+1)$,
Azuma's inequality on the centered increments bounds the return
probability by $C\exp(-c'l)$, so summing over $l$ bounds the expected
number of visits by $O(k+1)$.

For each deterministic time $t$, let $\mathrm{Visit}_{t,k}$ denote a
visit to both the band and the ball during the final phase prior to the
first lock. From this $\F_t$-measurable event, allow one bounded step
and iterate the exponential contraction while outside the ball. The
conditional probability of staying outside for $k$ steps and ending
above $z$ is at most $C\varrho^{k-1}e^{-\vartheta z}$. Summing over all
possible visits bounds the probability of such a first lock during the
final phase by
\[
 C e^{-\vartheta z}\sum_{k\ge1}\varrho^{k-1}
        \sum_t\Prb(\mathrm{Visit}_{t,k})
 \le C'e^{-\vartheta z}\sum_{k\ge1}(k+1)\varrho^{k-1}.
\]
The last visit identifies one term in this union. Integrating the bound
and adding the budget exception yields
$\E\norm{\mathrm{Bal}(\sigma)}\le C$.

Since $\Pi R_{\mathrm{tail}}=\Pi\mathrm{Bal}$, \eqref{eq:projerror}
writes $R(\sigma)-Lu_J$ as a scalar multiple of $s$ plus a transverse
vector of bounded first absolute moment. Because the locking coordinate
has bounded overshoot and every entry of $U_Js$ is positive, solving in
that coordinate bounds the expected absolute scalar as well. Thus
\eqref{eq:chase} and \eqref{eq:cost} yield bounded excess cost.
Algorithm~\ref{alg:proj} transmits $r-1$ coordinates, each subject to
the bit bound derived by summing \eqref{eq:bitsum}. Together the two
algorithms prove the upper bounds of Theorems~\ref{thm:square}
and~\ref{thm:rect}(ii).

\section{Multiple Optimal Allocations}\label{sec:multi}
Because Theorem~\ref{thm:quarter} allows almost all draws to be public,
the argument of Section~\ref{sec:lower} based on linearly many private
draws misses the relevant scale. At a deterministic time shortly before
the target, a large fluctuation of the public walk forces at least
$c'\sqrt n$ private corrections on a set of positive probability
whenever the expected excess cost is small. Under any such schedule
simulated with prescribed replies, the sum of the private signs has
standard deviation at least $\sqrt{c'}\,n^{1/4}$. The matching protocol
waits until just enough rounds remain to correct the public
fluctuation, then encodes the private error accumulated during
correction.

\subsection{A lower bound at a deterministic time}
In model~\eqref{eq:quarter}, write $D_t=\sum_{i\le t}X(i)$ for the
imbalance. The scores are $t\pm D_t/8$ and each score increment lies in
$[3/8,13/8]$, so $\sigma\le n\le\tau\le4n$ and $T=\tau$. At the first
lock the other score is short by at least $2(n-\sigma)$, whence
$\tau-\sigma\ge16(n-\sigma)/13$, or equivalently
\begin{equation}\label{eq:lag}
                  \tau-n\ge(3/13)(n-\sigma).
\end{equation}
Moreover, $\tau=n$ if and only if $D_n=0$. Conditional on the full
history and the chosen action just before draw~$n$, at most one of the
two equally likely increments can make the sum zero. Hence
$\mathcal R:=\E(\tau-n)\ge1/2$ even with unlimited feedback.

Set $l_0=\ceil{1000(1+\mathcal R)}$. If $l_0>\sqrt n/100$, the lower
bound already follows from $1+\mathcal R\le3\mathcal R$. Otherwise put
$t_-=n-l_0$. Markov's inequality and \eqref{eq:lag} give
$\Prb(\sigma\le t_-)\le13\mathcal R/(3l_0)<0.005$, while on
$\sigma>t_-$ we have $|D_{t_-}|<8l_0$.

Couple the draws by assigning an independent potential public sign to
each round, including rounds in which the scheduler skips action~0, and
let $D^{\mathrm{pub}}_{t_-}$ be the sum of these signs through~$t_-$.
Because each action precedes its draw, this coupling preserves the law.
Since $t_-/n\to1$, the central limit theorem yields
$\Prb(|D^{\mathrm{pub}}_{t_-}|\ge\sqrt n/2)>0.5$ for large~$n$. A union
bound with the early-lock estimate gives probability at least $0.49$
that the public displacement is this large and no lock has occurred by
$t_-$. On this event the imbalance lies in the stated interval. Since
each private correction changes the corresponding public increment by
at most six, the number $N_{\mathrm{pr}}$ of corrections satisfies
\begin{equation}\label{eq:np}
        6N_{\mathrm{pr}}\ge |D^{\mathrm{pub}}_{t_-}|-|D_{t_-}|
                    \ge (1/2-8/100)\sqrt n .
\end{equation}

Fix all public signs and random tapes, and simulate every binary string
of length at most~$b$ through~$t_-$ without a lock. Each simulation
fixes the positions and polarities of the corrections, so $D_{t_-}$ is
a fixed shift plus $N_{\mathrm{pr}}$ independent private signs. We need
only consider schedules with $N_{\mathrm{pr}}\ge0.07\sqrt n$. The
scalar form of Lemma~\ref{lem:pair} and a union bound yield
\[
                  0.49\le C2^b(1+l_0)n^{-1/4}.
\]
Thus $1+\mathcal R\ge c'n^{1/4}2^{-b}$. Combining this with
$\mathcal R\ge1/2$ and decreasing the constant for the finitely many
small~$n$ proves the lower bound in~\eqref{eq:curve}.

\subsection{Delayed private correction}
For the upper bound, first design a virtual schedule that ignores locks
through round~$n$. Run it in the real model until the same first lock,
then cancel communication and choose arbitrary actions. The leading
score on the virtual path grows by at least $3/8$ per step
after~$\sigma$, giving $3(n-\sigma)\le|D_n|$. By the overshoot bound,
the other score at~$\sigma$ has a deficit of at most
$2(n-\sigma)+13/8$. Since each subsequent step adds at least $3/8$, it
suffices to prove
\begin{equation}\label{eq:Dend}
                    \E|D_n|\le C(1+n^{1/4}2^{-b})
\end{equation}
for the virtual schedule.

Play action~0 until the first round~$t$ with $|D_t|\ge2(n-t)$, and set
$\rho=n-t$. Crossing this decreasing boundary gives $|D_t|\le2\rho+3$.
If $\rho\ge z$, the maximum absolute displacement of the public walk
over $n$ draws is at least $2z$. The two exponential martingale bounds
and integration yield
\begin{equation}\label{eq:remain}
        \Prb(\rho\ge z)\le 2\exp(-2z^2/n),\qquad
        \E\sqrt{\rho}\le C n^{1/4}.
\end{equation}
Condition on this initial public history. Small bounded values of
$\rho$ allow arbitrary completion. For larger~$\rho$ we use only
actions~$+$ and~$-$.

Over a block of $l$ steps, the possible mean shifts form the grid
$-4l,-4l+8,\ldots,4l$. Given an estimate $\widehat z$ of the actual
imbalance~$z$, clip $-\widehat z$ to the grid interval, round to a
nearest grid point (breaking ties in a fixed order), and schedule the
signs in a fixed order to realize that shift. The conditional expected
absolute imbalance after the block is bounded by
\begin{equation}\label{eq:grid}
       4+2|z-\widehat z|+(|z|-4l)_++\sqrt l .
\end{equation}
Indeed, rounding costs at most four, the clipping loss is 1-Lipschitz
in its argument, and the centered future sum has second moment~$l$.

\subsection{Correction under a fixed bit budget}
If $b=0$, apply \eqref{eq:grid} to all $\rho$ steps with
$\widehat z=z=D_t$. Otherwise reserve $q=\ceil{\rho^{0.6}}$ steps and
use the first $\rho-q$ steps to bring the conditional mean within four
of zero, which is possible since $2\rho+3<4(\rho-q)$ for large~$\rho$.
Conditional on the initial public history, the resulting imbalance~$z$
satisfies $\E z^2\le C\rho$ and $\Prb(|z|>4+y)\le2\exp(-y^2/(2\rho))$.

\paragraph{Initial estimate.}
Set $k_1=\min(b-1,\floor{0.1\log_2\rho})$, $n_1=2^{k_1}$, and
$w=\sqrt\rho/n_1$. Send a sign and $k_1$ index bits using the first
quantizer of Algorithm~\ref{alg:rec} on $z/\sqrt\rho$, decoding the
last cell as the signed value $(n_1-1)\sqrt\rho$. For index~$j$, let
$\omega=[n_1/(n_1-j)]^2$. As in \eqref{eq:omega}, $\E\omega\le C$.
Finite cells incur error at most $\omega w$. For $n_1\ge2$, the last
cell contributes at most $\E z^2/[(n_1-1)\sqrt\rho]\le Cw$ to the mean
error. For $n_1=1$, bound $\E|z|\le C\sqrt\rho$ directly.

If this packet exhausts the bits, finish using \eqref{eq:grid}. Since
$\sqrt q\le Cw$ and $\E(|z|-4q)_+\le C\rho\exp(-c'\rho^{0.2})$, the
resulting bound is $C(1+\sqrt\rho\,2^{-b})$. If bits remain, $w$ is of
order $\rho^{0.4}$. End communication and choose arbitrary remaining
signs if the index is last, $\omega>\rho^{0.05}$, or $|\widehat z|>2q$
(all three decisions use only the received code). The first two require
$|z|/\sqrt\rho\ge c'\rho^{0.025}$ for large~$\rho$, while in their
absence the third forces $|z|\ge q$ because $\omega w=o(q)$. Even a
loss of order~$\rho$ on these events adds only $O(1)$ in expectation.

\paragraph{Further packets.}
On the remaining paths, $|z-\widehat z|\le\omega w$. Keep $\omega$
fixed. While bits remain and $w$ exceeds a fixed $w_0\ge4096$, reserve
$q'=\ceil{4\omega w}$ rounds and use $q-q'$ draws to correct
$\widehat z$ on the grid. Initially $\omega w=o(q)$. After a full
refinement from scale~$y$, we have $q=\ceil{4\omega y}$ and
$|\widehat z|\le4+\omega(y+y^{0.9})$, while a full packet at $y>w_0$
uses at least three bits so that $w/y\le(1+y^{-0.1})/7<1/4$. In both
cases the shifted estimate can be brought within four of zero.

Let $k_{\mathrm{rem}}(w)$ be the smaller of the number of unused bits
and $\floor{(\log_2 w)/4}$, and encode the new imbalance relative to
the shifted estimate using this many bits with the refinement cells and
overflow code of Algorithm~\ref{alg:rec}. An overflow consumes the
entire packet, ends communication, and leaves the remaining signs
arbitrary. On success, add the decoded midpoint to the shifted
estimate, set $q=q'$, and update
$w\gets(w+w^{0.9})/(2^{k_{\mathrm{rem}}(w)}-1)$. A shortened packet
ends refinement immediately. In particular, a last packet of one bit
has just one valid cell and can increase the scale.

Overflow requires block noise larger in magnitude than $\omega w^{0.9}$.
The conditional probability of overflow is at most
$C\exp(-c'\rho^{0.12})$ in the first block and
$C\exp(-c'\omega y^{0.35})$ thereafter (since $w\ge y^{0.75}$ after a
full packet). Even if the remaining signs are arbitrary, the absolute
imbalance after overflow is bounded by a constant times the number of
rounds left at the start of the block. Weighting these probabilities by
$Cq$ in the first block and $C\omega y$ thereafter, and summing over
the geometrically decreasing full scales, gives $O(1)$.

\paragraph{Final error.}
After normal refinement, apply \eqref{eq:grid} to the remaining~$q$
steps. The last valid cell gives
$|\widehat z|\le4+\omega(y+y^{0.9})\le4q$, so clipping costs at most
$\omega w$ and $\sqrt q\le C(1+\omega w)$ (the case of no further
packet is covered by the initial estimates above). When the bits run
out, sum \eqref{eq:bitsum} with $k_{\mathrm{rem}}(w)$ in place of
$k(w)$. For full packets we use $2^{-k_{\mathrm{rem}}(w)}\le2w^{-1/4}$,
while a final shortened packet adds at most a constant to the two
correction terms. This yields
\[
 b\le\tfrac12\log_2\rho-\log_2 w+O(1),
 \qquad w\le C\sqrt\rho\,2^{-b}.
\]
If bits remain, the final scale is bounded. Since $\E\omega\le C$, the
conditional mean error is at most $C(1+\sqrt\rho\,2^{-b})$, and
\eqref{eq:remain} yields \eqref{eq:Dend}. Packet times depend only on
the public history and paid messages. The bit cap holds pathwise
because the real run deletes a suffix of the virtual communication.
This completes Theorem~\ref{thm:quarter}.

\section{Paired Evaluation and Finite-Target Experiments}\label{sec:bet}
In the paired evaluation of Section~\ref{sec:intro}, the evaluator may
inspect the evidence before all four games finish. For each metric, a
\emph{crossing} is the first inspection at which the evidence meets all
threshold conditions for a label. At that point the metric locks
permanently, with ties resolved by a fixed priority rule.

For a contrast $x\in[-1,1]$, consider the null hypothesis that its mean
is at most $\theta$, where $-1<\theta<1$. A fixed wager $\gamma\in(0,1)$
multiplies capital by
\[
       f_{\gamma,\theta}(x)=1+\gamma\,\frac{x-\theta}{1+\theta}.
\]
Under the null, the expected multiplier is at most one, so over
independent complete rounds the product starting at one is a nonnegative
supermartingale. Reaching a threshold~$h$ provides evidence against the
null. Taking logarithms gives an additive score with target
$\ell=\ln h$.

In the paired example we use a mixture of ten wagers, one of which
attains the largest expected log gain under both actions. Except with
exponentially small probability, its log capital at an upward lock lies
within a constant of~$\ell$. Proposition~\ref{prop:mix} explains when
we can analyze sampling cost through that single score. We retain the
mixture itself for error control across multiple inspections.

\subsection{Sampling cost under a dominant wager}
For each primary metric~$j$, the criterion for an upward lock is
$\sum_k \pi_{jk}\exp(S_{jk}(t))\ge\exp(\ell)$, where the fixed weights
are positive and sum to one. The finitely many log capitals have bounded
increments generated by the same action observation. We call a wager
\emph{dominant} for metric~$j$ if its mean log increment strictly
exceeds that of every competitor under every action. Write $S_j$ for its
log capital and $\pi_{j,*}$ for its weight.

\begin{prop}\label{prop:mix}
Replace the score crossing in Definition~\ref{def:protocol} by the
mixture rule above, and suppose that the dominant scores satisfy
\eqref{eq:means}. Assume that, uniformly over admissible protocols, the
probability that any primary metric first locks on a competing label is
$O(\exp(-c'\ell))$ and that extra labels reveal no information before
the first primary lock. Choose each action before the round, with no
further scheduling decision within the round. Require every upward
lock recorded at an interim inspection to meet the mixture threshold on
the preselected full observation of that round. Allow only the terminal
charge to differ from the nominal cost, and only by a bounded amount.
Require incomplete runs to use at least $\floor{H/c_{\max}}-O(1)$ draws.
Then Theorems~\ref{thm:square} and~\ref{thm:rect} apply to the dominant
scores, with $L=\ell+\max_j\ln(1/\pi_{j,*})$ sufficient for the upper
bounds.
\end{prop}
\begin{proof}
Index stopping times by rounds, including a round in which a single
metric locks at an interim inspection. By persistence, any upward lock
also satisfies the mixture threshold on the corresponding full
observation. When sampling stops early, include the latent full
increment in the round filtration for the stopped-martingale
calculation. The scheduler still sees only paid observations.

Bounded increments force at least $c'\ell$ draws before an upward lock.
Each difference between the dominant score and a rival has uniformly
positive conditional drift, so summing the exponential deviation bounds
over the finitely many wagers and all $t\ge c'\ell$ yields an
exceptional probability of $O(\exp(-c''\ell))$. Outside this event, the
dominant score is the largest log capital at every upward lock. It is
therefore at least~$\ell$ and at most $L$ plus one step, since
reaching~$L$ alone suffices to lock.

To bound the probability of an incomplete run, repeat the argument
in the proof of Lemma~\ref{lem:cost} with threshold $L$ and
$\floor{H/c_{\max}}-O(1)$ draws. Since the exceptional contributions
from competing labels and wagers are $O(\ell e^{-c'\ell})$ in
unconditional expectation for some $c'>0$, we obtain the bounds
through~\eqref{eq:counts}. In Section~\ref{sec:lower}, before deletion,
restrict $\mathrm{Typ}_i$ to runs on which all primary locks are
upward and the dominant wager leads at each such lock. This costs
$o(1)$ in total probability. Evaluate $S_j(\sigma)$ on the full
observation of round~$\sigma$, including any latent increment. The
restarts still use the original continuation law and the bounds on
retained prefixes.

Form the hidden space from differences of dominant increments sharing a
public symbol, keeping the remaining observations in each atom for
Lemma~\ref{lem:pair}. Replace the deficit in~\eqref{eq:chase} by
$(L-S_j)_+$, and choose $w_0$ so that regular large blocks keep more
than $L-\ell$ score units in reserve. At an upward first lock led by
the dominant score, the band in the last-visit argument becomes
$[\ell-Ck,L]$. Its width remains $O(k+1)$, so the same contraction
estimate applies once we account for the exceptional paths above.
\end{proof}

\subsection{A simultaneous guarantee for six contrasts}
For a common starting state, let $\win_{ij}\in\{0,1\}$ indicate a
defender win. Row~$i$ specifies the defender version and column~$j$ the
entrant version (0 for old, 1 for new). The four outcomes may be
dependent within a round, while the potential four-tuples are i.i.d.\ in
the prescribed order of starting states. Define the two primary improvements by
\begin{equation}\label{eq:contrast}
 X_{\Dr}=\frac{\win_{10}+\win_{11}-\win_{00}-\win_{01}}{2},\qquad
 X_{\En}=\frac{\win_{00}+\win_{10}-\win_{01}-\win_{11}}{2}.
\end{equation}
The four auxiliary contrasts are $\win_{1j}-\win_{0j}$ and
$\win_{i0}-\win_{i1}$ for $i,j\in\{0,1\}$. All six lie in $[-1,1]$.

Set $\delta=0.02$. For each contrast~$X$, direction
$\varsigma\in\{-1,1\}$ and boundary $\theta\in\{-\delta,\delta\}$, test
$\varsigma\E X\le\theta$. In an opened round~$i$, let $z_i$ be the
minimum of $\varsigma X_i$ over all completions of unseen outcomes. At
any inspection with $t$ opened rounds, set
\begin{equation}\label{eq:wealth}
 \mathcal K_{\varsigma,\theta}=\frac1{10}\sum_{k=1}^{10}
       \prod_{i=1}^{t} f_{2^{-k},\theta}(z_i).
\end{equation}
At each inspection, update the existing factor for that round in every
product. An upward lock requires $\mathcal K_{+,\delta}\ge h$, a
downward lock requires $\mathcal K_{-,\delta}\ge h$, and an in-band lock
requires both $\mathcal K_{+,-\delta}$ and $\mathcal K_{-,-\delta}$ to
reach or exceed $h$ at the same inspection. The evaluator keeps the
auxiliary indicators private and stops sampling as soon as both primary
metrics lock.

\begin{prop}\label{prop:safe}
If pausing and scheduling leave the potential outcomes unchanged, the
probability of any incorrect lock among the six contrasts across
arbitrarily many inspections is at most $12/h$. At $h=240$ this bound is
$0.05$.
\end{prop}
\begin{proof}
Consider first the complete values $\varsigma X_i$ in place of $z_i$.
Under the null, the next multiplier has conditional expectation at most
one, so each product is a nonnegative supermartingale starting at one in
the complete round filtration. At equality this is the fixed-wager
martingale of \cite[Sec.~4, Eq.~(23), Proposition 2]{bet}, with
observation $(1+\varsigma X_i)/2$, null mean $(1+\theta)/2$ and betting
fraction $2\gamma/(1+\theta)$. A fixed mixture preserves the
supermartingale property under the full one-sided null.

Since each factor increases in its observation, the complete capital at
any prefix length dominates the partial capital at every inspection of
that prefix. It therefore suffices to work in the complete round
filtration. Stop the complete process when it first reaches or
exceeds~$h$ or at a deterministic horizon, whichever comes first.
Letting the horizon tend to infinity bounds the probability that the
process ever reaches or exceeds~$h$ by $1/h$.

For a fixed direction, the derivative with respect to $\theta$ is
$-\gamma(1+z)/(1+\theta)^2\le0$, so among the true nulls it suffices to
protect the smallest boundary. Every incorrect lock rejects at least one
true null, so a union bound over two directions and six contrasts proves
the result. The prefix comparison depends on preserving both the
potential outcomes and the order of starting states. Keeping only the
fastest completed rounds, for example, can invalidate it.
\end{proof}

\subsection{A paid terminal outcome}\label{sec:pair}
In the paired game model (Pair), the outcomes in row order are
\[
 (\win_{00},\win_{01},\win_{10},\win_{11})=(\win_{00},0,1,\Gamma).
\]
The first and last outcomes are independent Bernoulli variables with
success probabilities $0.90$ for $\win_{00}$ and $0.95$ for $\Gamma$.
The scheduler chooses the action before each round. Both actions cost
four segments for the first inspection, at which the evaluator observes
the first three outcomes. The short action ($\Quick$) ends there,
whereas the complete action ($\Full$) costs another 36 segments to
reveal $\Gamma$ unless both primary metrics have already locked. The
scheduler sees $\win_{00}$ as the public symbol alongside the other
public fields of Definition~\ref{def:protocol}.

The mean improvements are $0.525$ for the defender and $0.475$ for the
entrant. In that order, the upward endpoints are
\begin{equation}\label{eq:endpoints}
 \Full:\ \left(\frac{1+\Gamma-\win_{00}}{2},\frac{1+\win_{00}-\Gamma}{2}\right),
 \qquad
 \Quick:\ \left(\frac{1-\win_{00}}{2},\frac{\win_{00}}{2}\right).
\end{equation}
Revealing the last outcome cannot decrease either upward endpoint, so
upward locks at the first inspection persist.

Write $\phi(x)=\ln f_{1/2,\delta}(x)$. The expected log factor is
concave in~$\gamma$, and its derivative at $1/2$ is
$\E[(x-\delta)/(1+\delta+(x-\delta)/2)]$. For the endpoints
in~\eqref{eq:endpoints}, evaluating this expectation over the four
atoms of the joint Bernoulli law gives approximately
$(0.38838,0.35494)$ under~$\Full$ and $(0.02027,0.34088)$
under~$\Quick$. By concavity, these positive derivatives make $1/2$
strictly dominant for both metrics. Proposition~\ref{prop:safe} bounds
the probability of a competing primary lock by $12e^{-\ell}$. In
defender and entrant order, the mean columns are
\[
 \mu_{\Full}\simeq(0.218552,0.198444)\st,\qquad
 \mu_{\Quick}\simeq(0.012264,0.189193)\st.
\]
With costs 40 and 4, \eqref{eq:lp} yields $u\simeq(4.54658,0.51672)\st$,
$\lambda\simeq(174.07137,9.85880)\st$ and $v\simeq183.93018$.

Set $\Phi_1=\phi(1/2)-\phi(0)$ and $\Phi_2=\phi(1)-\phi(1/2)$. Strict
concavity gives $\Phi_1>\Phi_2>0$. Under~$\Full$, varying $\Gamma$ at
fixed $\win_{00}$ yields score differences $(\Phi_1,-\Phi_2)\st$ and
$(\Phi_2,-\Phi_1)\st$. These remain linearly independent after applying
$U^{-1}$, so $r=2$, ruling out every support containing $\Full$
in~\eqref{eq:abs}. For the sole remaining candidate, the singleton
$\Quick$, the two public score vectors exchange coordinates and are
noncollinear, so they cannot both lie on the mean line of~$\Quick$.
Hence $\chi=0$, and for sufficiently large fixed~$K$ the leading bit
requirement is $\log_2\ell$ with $\ell=\ln h$.

\subsection{Finite-target experiments}\label{sec:exp}
In controlled simulations we recorded how often the scheduler received a
refinement and compared the time between locks with the savings in
sampling cost. We measure cost in simulation segments for Pair and in
rounds for the other models.

\subsubsection{Models and paired comparisons}
We compare Pair with a three-metric model, D3. In each round we draw six
independent Bernoulli variables. For each $i=1,2,3$, $\Psi_i$ has
success probability $0.5$ and $\Gamma_i$ has success probability $0.8$.
Action~$j$ costs one unit. The evaluator observes all three $\Psi_i$ and
only the bonus $\Gamma_j$, while the scheduler sees none of these
variables directly. The upward lower endpoint for metric~$i$ is
\begin{equation}\label{eq:D3}
 x_i=0.25+0.25\Psi_i+0.5\Gamma_i\,\one_{\{i=j\}} .
\end{equation}
For a downward test, the missing bonus takes its largest possible value
before reversing the sign. Apply \eqref{eq:wealth} until all three
metrics lock. Since every upward endpoint is at least $0.25$, only
upward locks are possible and $1/2$ strictly dominates. The mean matrix
has diagonal entries approximately $0.311096$ and off-diagonal entries
$0.159070$, giving $v\simeq4.767695$. Varying the three $\Psi_i$
produces three linearly independent directions under each action, so
$r=3$ and $\chi=0$. Both models use $H=\floor{10000\ell}$ and
$L=\ell+\ln10$.

Within each replication, all methods share the same potential
observations indexed by round and choose each action before observing
that round's data. Before the first lock, a rule serving the lowest
score in Pair selects $\Full$ if the defender is behind or tied and
$\Quick$ otherwise. In D3 it selects the lowest-scoring metric, breaking
ties by index. We compare four rules.
\begin{itemize}
\item The public prediction rule $\po$ sums the conditional mean
scores given past actions and public symbols, ignoring the absence of
a lock. It is one of the zero-bit policies over which $V_0$ is defined.
\item The rule $\flw$ acts on the actual paid dominant scores. The first
choice requires no feedback. From the second round through the first
locking round, each choice costs one bit in Pair and two in D3.
\item The recursive correction rule $\re$ follows
Algorithm~\ref{alg:rec}. Once communication ends and
before the first lock, it applies the lowest-score rule to
$\widehat S-U_JF\widehat\eta$, updating $\widehat S=U_J\widehat R$ from
public data and keeping the last valid reconstruction (or zero if there
is none).
\item The single-packet rule follows $\re$ through the initial packet
and then switches directly to the same lowest-score rule. Until the
first lock it updates $\widehat S$ from public data and holds
$\widehat\eta$ fixed at the initial reconstruction, or at zero if the
packet is rejected.
\end{itemize}
After the first lock, all rules coincide. In Pair they choose $\Full$ if
the defender remains unlocked and $\Quick$ if the entrant remains
unlocked. In D3 they serve the first unlocked metric by index.

For each model and target, we selected the tuning parameters on
development paths and evaluated the resulting rules on independent test
paths. We paired the rules over whole replications and charged
incomplete runs the full budget. Appendix~\ref{app:exp} gives the
development grid, sample sizes and interval construction.

\subsubsection{Lock gaps across targets}
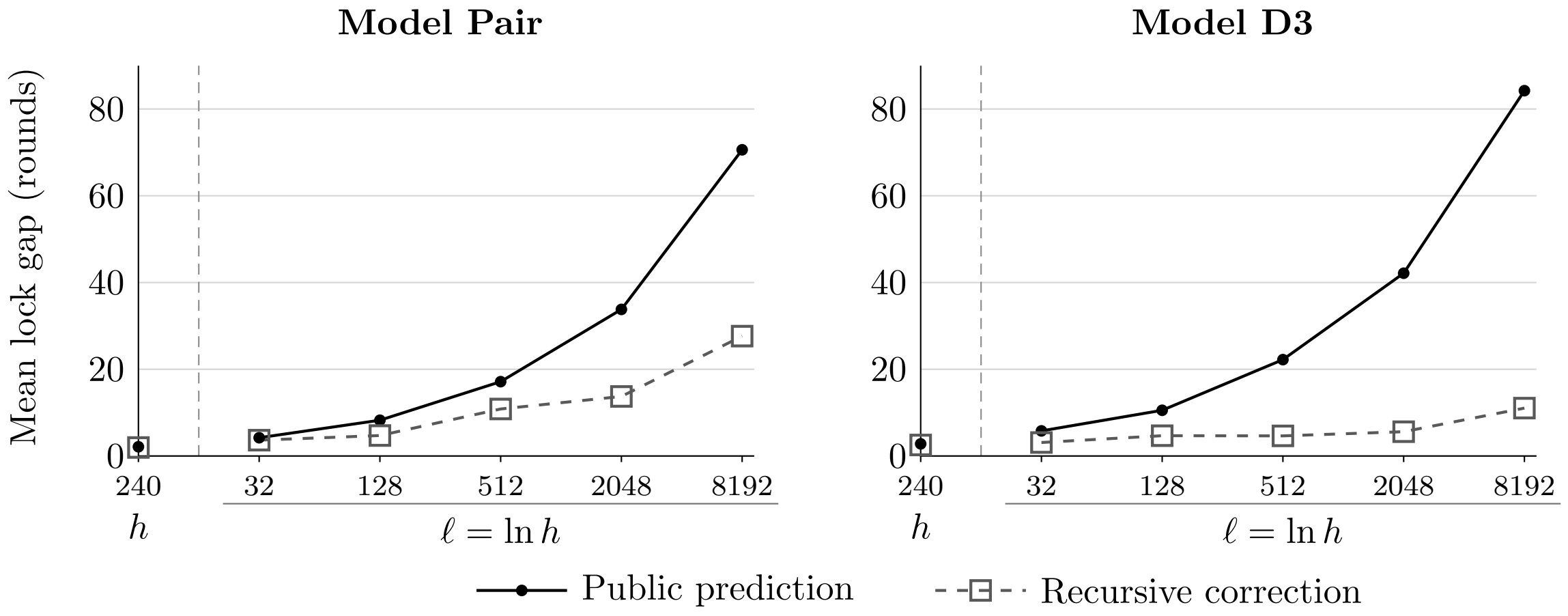
\begin{figure}[ht]
\centering
\begin{tikzpicture}[x=1.17cm,y=.042cm,font=\small]
\foreach \off/\ttl in {0/Model Pair,7.58/Model D3}{
\begin{scope}[xshift=\off cm]
\node[above] at (2.5,94) {\textbf{\ttl}};
\foreach \tick in {0,20,40,60,80}{
\draw[black!16] (0,\tick)--(5.1,\tick);
\node[left] at (0,\tick) {\tick};}
\draw[black!45,densely dashed] (.5,0)--(.5,90);
\draw[black] (0,90)--(0,0)--(5.1,0);
\foreach \pos/\lbl in {0/240,1/32,2/128,3/512,4/2048,5/8192}{
\draw[black] (\pos,0)--(\pos,-1.4);
\node[below,font=\scriptsize] at (\pos,-1.5) {\lbl};}
\node[below] at (0,-10) {$h$};
\draw[black!55] (.7,-11)--(5.3,-11);
\node[below] at (3,-11) {$\ell=\ln h$};
\end{scope}}
\draw[black,thick] (1,4.21)--(2,8.25)--(3,17.14)--(4,33.80)--(5,70.60);
\draw[black!65,thick,dashed] (1,3.65)--(2,4.72)--(3,10.84)--(4,13.73)--(5,27.64);
\foreach \ix/\yst in {0/2.13,1/4.21,2/8.25,3/17.14,4/33.80,5/70.60}
 \fill[black] (\ix,\yst) circle (1.6pt);
\foreach \ix/\yst in {0/1.96,1/3.65,2/4.72,3/10.84,4/13.73,5/27.64}
 \draw[black!65,thick] (\ix,\yst) ++(-2.7pt,-2.7pt) rectangle ++(5.4pt,5.4pt);
\begin{scope}[xshift=7.58cm]
\draw[black,thick] (1,5.79)--(2,10.54)--(3,22.22)--(4,42.14)--(5,84.23);
\draw[black!65,thick,dashed] (1,3.11)--(2,4.68)--(3,4.64)--(4,5.60)--(5,11.04);
\foreach \ix/\yst in {0/2.80,1/5.79,2/10.54,3/22.22,4/42.14,5/84.23}
 \fill[black] (\ix,\yst) circle (1.6pt);
\foreach \ix/\yst in {0/2.54,1/3.11,2/4.68,3/4.64,4/5.60,5/11.04}
 \draw[black!65,thick] (\ix,\yst) ++(-2.7pt,-2.7pt) rectangle ++(5.4pt,5.4pt);
\end{scope}
\node[rotate=90] at (-.93,46) {Mean lock gap (rounds)};
\draw[black,thick] (2.8,-31)--(3.55,-31) node[right] {Public prediction};
\fill[black] (3.175,-31) circle (1.6pt);
\draw[black!65,thick,dashed] (6.6,-31)--(7.35,-31)
  node[right,black] {Recursive correction};
\draw[black!65,thick] (6.975,-31) ++(-2.7pt,-2.7pt) rectangle ++(5.4pt,5.4pt);
\end{tikzpicture}
\caption{Lock gaps in the initial paired study. The first target is
$h=240$ ($\ell\simeq5.48$). The other labels give $\ell$ directly.
Targets are equally spaced categories. Lines connect sample means
only among the targets labeled by $\ell$, with no fit or
extrapolation.}\label{fig:trend}
\end{figure}

The \emph{lock gap} counts rounds from the first lock to the final lock.
On incomplete runs we count through the last round sampled, recording
zero if no metric locks. All reported runs completed.
Figure~\ref{fig:trend} plots its mean against the target. Although an
exit halts refinement, the scheduler can still use earlier packets. In
Pair at $\ell=2048$, the quantizer in $\re$ exited on about $95\%$ of
paths, yet the mean gap fell from about 34 rounds under $\po$ to 14
under $\re$. The single-packet rule averaged about 17 rounds, so the
initial message accounted for most of the reduction
(Tables~\ref{tab:scale} and~\ref{tab:initial-controls}).

\begin{table}[ht]
\caption{Initial paired study. Gaps are mean rounds. Bits and exits
refer to $\re$. The maximum is observed over the test paths.}
\label{tab:scale}
\centering\small
\begin{tabular}{@{}llrrrrr@{}}
\toprule
Model & Target & $\po$ gap & $\re$ gap & Mean bits & Max bits & Exit rate\\
\midrule
Pair & $h=240$ & 2.13 & 1.96 & 6.51 & 18 & 99.2\%\\
  & $\ell=32$ & 4.21 & 3.65 & 7.27 & 18 & 97.7\%\\
  & $\ell=128$ & 8.25 & 4.72 & 7.89 & 34 & 99.2\%\\
  & $\ell=512$ & 17.14 & 10.84 & 8.14 & 34 & 100.0\%\\
  & $\ell=2048$ & 33.80 & 13.73 & 9.06 & 24 & 95.4\%\\
  & $\ell=8192$ & 70.60 & 27.64 & 10.91 & 26 & 94.5\%\\
\midrule
D3 & $h=240$ & 2.80 & 2.54 & 20.96 & 21 & 94.9\%\\
  & $\ell=32$ & 5.79 & 3.11 & 16.10 & 30 & 89.5\%\\
  & $\ell=128$ & 10.54 & 4.68 & 18.57 & 30 & 94.1\%\\
  & $\ell=512$ & 22.22 & 4.64 & 43.12 & 54 & 60.2\%\\
  & $\ell=2048$ & 42.14 & 5.60 & 50.44 & 60 & 56.1\%\\
  & $\ell=8192$ & 84.23 & 11.04 & 61.31 & 75 & 79.3\%\\
\bottomrule
\end{tabular}
\end{table}

In Pair, $\re$ shortened the gap at both $h=240$ and $\ell=512$ without
lowering mean cost. At $h=240$ the mean saving ($\po$ minus $\re$) was
$-0.43$ segments (marginal 95\% normal approximation interval
$[-1.92,1.06]$). At $\ell=512$, $\re$ cost about $7.14$ extra segments.

At $\ell=2048$, $\flw$ achieved the shortest mean gaps in both models.
In Pair, $\flw$ averaged about $10{,}400$ bits per run, compared with
about 9 for $\re$. In D3 the mean gap fell from about 15 rounds with a
single packet to 5.6 rounds under $\re$ (Tables~\ref{tab:scale}
and~\ref{tab:initial-controls}).
\begin{table}[ht]
\caption{Initial study at $\ell=2048$. Mean lock gaps for $\flw$ and
the single-packet rule, with mean feedback bits per run for $\flw$.}
\label{tab:initial-controls}
\centering\small
\begin{tabular}{@{}lrrr@{}}
\toprule
Model & $\flw$ gap (rounds) & $\flw$ bits & Single-packet gap (rounds)\\
\midrule
Pair & $2.23$ & $10{,}380.78$ & $17.03$\\
D3 & $0.79$ & $19{,}548.74$ & $15.21$\\
\bottomrule
\end{tabular}
\end{table}

At $\ell=2048$, all four prespecified simultaneous intervals for
$\po$ minus $\re$ on cost and gap included zero. We used the same
empirical Bernstein bound in the initial and confirmation studies,
targeting 95\% joint coverage separately in each. Both used the same cost
adjustment and clipping rules in Pair and raw paired differences in
D3 (Appendix~\ref{app:exp}).

\subsubsection{Independent confirmation at a fixed target}
\begin{figure}[ht]
\centering
\begin{tikzpicture}[x=.085cm,y=1cm,font=\small]
\foreach \off/\endpt/\lo/\hi/\cen/\name in
{0/70/13.91/67.49/40.703/Pair (segments),7.15/24/5.49/21.70/13.591/D3 (rounds)}{
\begin{scope}[xshift=\off cm]
\pgfmathsetmacro{\xfac}{70/\endpt}
\begin{scope}[xscale=\xfac]
\draw[black] (0,0)--(\endpt,0);
\draw[black!45,dashed] (0,0)--(0,1.15);
\foreach \ps in {0,.5,1}{
 \pgfmathtruncatemacro{\num}{\ps*\endpt}
 \draw[black] (\num,0)--(\num,-.06) node[below] {\num};}
\draw[black!75,very thick] (\lo,.58)--(\hi,.58);
\draw[black!75,thick] (\lo,.45)--(\lo,.71) (\hi,.45)--(\hi,.71);
\node[fill=black,circle,inner sep=2.3pt] at (\cen,.58) {};
\node[above] at (.5*\endpt,1.22) {\textbf{\name}};
\end{scope}
\end{scope}}
\end{tikzpicture}
\caption{Sampling cost saved by recursive correction at $\ell=2048$.
Dots mark the interval centers and bars give the simultaneous 95\%
intervals. Table~\ref{tab:confirm} also reports the raw paired
differences. The two panels use different units and scales.}\label{fig:cost}
\end{figure}
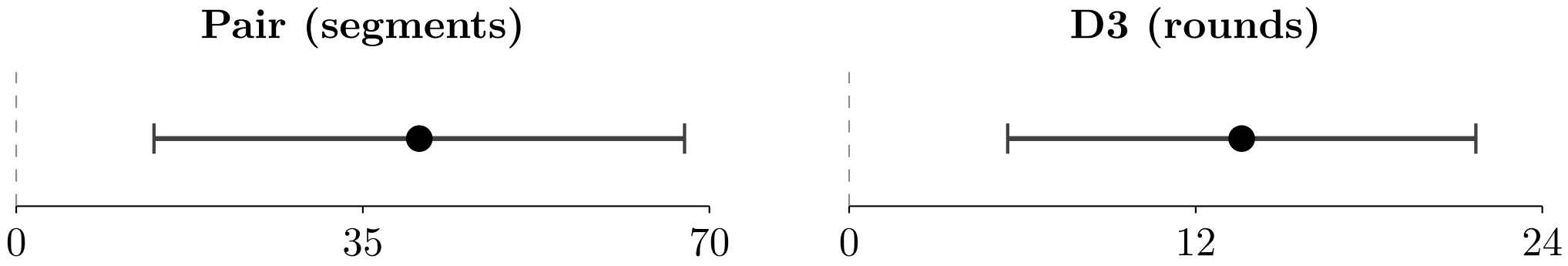

We compared the fixed $\po$ and $\re$ rules on $65{,}536$ new paired
replications per model at $\ell=2048$. Table~\ref{tab:confirm} reports
the raw mean differences alongside the centers used for inference. For
cost in Pair, the two differ because the interval uses a
stopped-martingale adjustment that preserves the expectation before
clipping. Figure~\ref{fig:cost} plots the centers and simultaneous
intervals in each model's cost units. The range term in the empirical
Bernstein bound~\eqref{eq:bern} accounts for about 96--97\% of the
half-width of each of the four intervals in Table~\ref{tab:confirm}.

\begin{table}[ht]
\caption{Independent confirmation at $\ell=2048$. Positive differences
favor $\re$. The four intervals target joint 95\% coverage.
Costs use segments in Pair and rounds in D3. Gaps use rounds throughout.}
\label{tab:confirm}
\centering\small
\begin{tabular}{@{}llrrrrr@{}}
\toprule
Model & Outcome & $\po$ & $\re$ & Raw difference & Center & Interval\\
\midrule
Pair & Cost & $377{,}200.84$ & $377{,}161.31$ & 39.537 & 40.703 & $[13.91,67.49]$\\
  & Gap & 33.43 & 13.80 & 19.628 & 19.628 & $[7.47,31.79]$\\
D3 & Cost & $9{,}791.67$ & $9{,}778.08$ & 13.591 & 13.591 & $[5.49,21.70]$\\
  & Gap & 42.38 & 5.57 & 36.810 & 36.810 & $[28.61,45.01]$\\
\bottomrule
\end{tabular}
\end{table}

Relative to $\po$, $\re$ saved $0.0105\%$ of total cost in Pair and
$0.1388\%$ in D3. In both models the main change in \eqref{eq:cost} was
a reduction in post-lock expenditure $\Waste$, which accounts for a
small share of total cost, while mean overshoot $\Ov$ changed little
(Table~\ref{tab:confirm-details}).

\begin{table}[!ht]
\caption{Cost decomposition and communication in the independent
confirmation at $\ell=2048$. Arrows compare $\po$ with $\re$ in
each model's cost units. Each packet received by $\re$ before the
first lock counts as one query at full bit cost, even on overflow.
Only packets that pass the overflow and scale checks are valid.}
\label{tab:confirm-details}
\centering\small
\begin{tabular}{@{}lrr@{}}
\toprule
Measure & Pair & D3\\
\midrule
Mean $\Waste$ ($\po$ to $\re$) & $68.46\to27.95$ & $15.71\to2.08$\\
Mean $\Ov$ ($\po$ to $\re$) & $445.60\to445.56$ & $11.68\to11.67$\\
Mean bits used by $\re$ & 9.03 & 50.58\\
Maximum bits observed for $\re$ & 24 & 60\\
Mean queries by $\re$ & 1.51 & 7.43\\
At least two valid packets for $\re$ & 29.89\% & 88.68\%\\
Quantizer exit for $\re$ & 95.80\% & 55.37\%\\
\bottomrule
\end{tabular}
\end{table}

A second valid packet occurred much more often in D3 than in Pair.
In Pair, $\re$ stopped refining on $50.09\%$ of runs because the
public prediction moved too far, on $43.22\%$ because the next block
was infeasible, and on $2.49\%$ because a packet overflowed.
In D3, a refinement packet overflowed on $50.86\%$ of $\re$ runs,
and the next block was infeasible on a further $4.51\%$.

The prescribed feedback limits for $\re$ were 24 bits in Pair and
60 bits in D3. Both observed maxima matched the limits. Every
confirmation run ended with correct locks within both budgets.

In a separate exploratory study (Study~2 in Appendix~\ref{app:exp}),
we tested a schedule with wider quantization ranges and saturation.
At $\ell=2048$, it averaged $30.05$ bits and a gap of $4.53$ rounds in
Pair. In D3 the mean gap was $2.68$ rounds at an average of $48$ bits.
At $\ell=8192$ in Pair, its mean saving over $\re$ was $18.57$ segments
(marginal approximate 95\% interval $[-16.49,53.63]$).

\subsubsection{The support condition for projection}
To isolate the effect of a public disturbance, take three direct scores
with unit costs and $U=I_3+\one\one\st$, so $u=\lambda=\one/4$ and
$v=3/4$. Draw independent symmetric signs $A,\xi$ each round, reveal
only $A$, and put $Y=UZ$. For $\kappa\in\{0,1\}$, set
\begin{equation}\label{eq:proj-test}
\begin{aligned}
 Z_{a,1}&=\unit_a+
  [\xi(\unit_1+\unit_2)+A(\unit_1-\unit_2+\kappa\unit_3)]/8
                       &&(a=1,2),\\
 Z_{3,1}&=\unit_3+\xi(\unit_1-\unit_2)/8 .
\end{aligned}
\end{equation}
Both models share the hidden space $G=\spn(\unit_1,\unit_2)$. When
$\kappa=0$, the direction $s=(1/2,1/2,0)\st$ is absorbable. When
$\kappa=1$, actions 1 and 2 perturb the third coordinate, and neither
singleton support contains their hidden direction. The coefficient
therefore rises from $1/2$ to one.

The projected protocol $\Pro$ anchors action 1 in
Algorithm~\ref{alg:proj} and encodes only the hidden difference between
coordinates 1 and 2. The zero-bit control $\Nul$ applies the same public
updates with zero hidden correction, while $\re$ encodes both hidden
coordinates. Applying $\Pro$ when $\kappa=1$ tests what happens outside
its sufficient conditions.

In the final phase, let $d_{\mathrm{tail}}$ denote the difference
between the first two count-coordinate increments accumulated since the
start of that phase. If the difference is nonpositive, its next change
is $1+A/4$, and otherwise it is $-1+A/4$. Induction gives
$|d_{\mathrm{tail}}|\le1.25$. Over the $t_{\mathrm{tail}}$ steps to the
first lock, the third coordinate changes by
$\kappa\sum_{k\le t_{\mathrm{tail}}}A_k/8$. By stopped martingale
isometry, the second moment of this change is
$\kappa^2\E t_{\mathrm{tail}}/64$. Observing the sign after the draw
cannot give actions 1 and 2 a mean drift that would cancel this
displacement.

\begin{table}[ht]
\caption{Projected correction in the three-score example. Bits and
exit rates refer to $\Pro$ at $\kappa=0$. The last four columns are
mean lock gaps. Only the last column uses $\kappa=1$.}
\label{tab:proj}
\centering\small
\begin{tabular}{@{}rrrrrrr@{}}
\toprule
$\ell$ & Mean / max bits & Exit rate & $\Nul$ & $\Pro$ & $\re$ & $\Pro$ ($\kappa=1$)\\
\midrule
512 & 9.60 / 12 & 65.0\% & 3.68 & 3.50 & 2.37 & 3.63\\
$2{,}048$ & 10.65 / 13 & 61.1\% & 4.64 & 4.11 & 0.59 & 4.18\\
$8{,}192$ & 12.08 / 13 & 29.7\% & 7.81 & 5.36 & 0.58 & 5.65\\
$32{,}768$ & 13.84 / 16 & 57.6\% & 10.88 & 4.21 & 0.64 & 5.64\\
\bottomrule
\end{tabular}
\end{table}

At $\ell=32{,}768$ with closed support, $\Pro$ averaged $24{,}576.19$
rounds, just $0.19$ rounds above the linear programming benchmark
$v\ell=24{,}576$. It saved $1.56$ rounds over $\Nul$ (marginal paired
95\% normal interval $[1.21,1.92]$) and cost $1.22$ rounds more than
$\re$ (interval $[0.11,2.33]$). With at most 32 bits of feedback per
run, $\re$ averaged $24{,}574.97$ rounds, $1.03$ rounds below $v\ell$.
In this example, every score increment is positive and all metrics
lock within budget on every path. Thus $\Ov\ge0$, $\Waste\ge0$ and
$\zeta=0$, so \eqref{eq:cost} gives a lower bound of $v\ell$ on the
expected cost. The stopped martingale term
$-\sum_j\lambda_j M_j(\tau_j)$ in the proof of Lemma~\ref{lem:cost}
has mean zero but can have a negative average over 512 runs.

Table~\ref{tab:proj} shows that without closure the gap for $\Pro$
rose across the first three targets and then dipped slightly.

\section{Models Sharing a Mean Program and Open Problems}\label{sec:end}
Under Theorem~\ref{thm:rect}(ii), the hidden space and the support
test \eqref{eq:abs} determine the bit coefficient. With multiple
optimal allocations, a single mean program can yield four distinct
coefficients, as Table~\ref{tab:map} shows.

To compare the last four rows of Table~\ref{tab:map}, fix the three
mean columns of \eqref{eq:quarter}, the unit costs and the two metrics
with target $\ell$, and write $\Upsilon_{\perp}=(1,-1)\st/8$.
If action 0 has noise $\xi\one/8$ for a symmetric sign $\xi$, using it
exclusively makes both scores lock together. The laws of $+$ and $-$
need only satisfy the model assumptions with their given means.
Under action 0 the mean gain is one, the overshoot is bounded and the
budget covers every path, so zero bits suffice for bounded excess cost.

In the last two rows, the increment equals the chosen mean column
plus $\xi\Upsilon_{\perp}$ or $(\xi_1,\xi_2)\st/8$, respectively.
The signs are private and the public symbol is constant.
Appendix~\ref{app:same} proves both coefficients, with all three
actions allowed in the lower bounds.

\begin{table}[ht]
\caption{Communication needed for bounded excess sampling cost.
The right column gives the coefficient of $\log_2\ell$ in $B_K$
for sufficiently large fixed $K$, up to a bounded additive remainder.
The last four rows have identical mean columns and costs.}
\label{tab:map}
\centering\small
\begin{tabular}{@{}>{\raggedright\arraybackslash}p{.20\linewidth}>{\raggedright\arraybackslash}p{.51\linewidth}>{\raggedright\arraybackslash}p{.22\linewidth}@{}}
\toprule
Result & Conditions & Bit coefficient\\
\midrule
Theorem~\ref{thm:square} & Invertible square matrix, positive allocation and prices &
$(r-\chi)/2$\\
Theorem~\ref{thm:rect}(i) & Unique allocation, positive prices, active noise~outside~$\Vsp$ &
None. Full feedback leaves $\Theta(\sqrt\ell)$ excess\\
Theorem~\ref{thm:rect}(ii) & Unique allocation, positive prices, active increments~in~$\Vsp$ &
$(r-\chi)/2$ in active coordinates\\
\midrule
Common motion & Equal perturbations in the two scores of action 0 & $0$\\
Theorem~\ref{thm:quarter} & Public walk and private corrections in
\eqref{eq:quarter}, integer target $\ell=n\ge1$, $H=4n$ & $1/4$\\
Private transverse noise & Every action has noise $\xi \Upsilon_{\perp}$ & $1/2$\\
Two private signs & Every action has noise $(\xi_1,\xi_2)\st/8$ with independent symmetric signs & $1$\\
\bottomrule
\end{tabular}
\end{table}

Liu and Song \cite[Theorem~2(b)]{ls} study the minimum expected sample
size for independent streams observed in parallel until a common stop.
Under the hypotheses of their theorem, ties among least-separated
alternatives give a Gaussian-maximum correction, and the exponent
$1/4+\epsilon/2$ appears in a remainder bound. For our fixed evaluator,
the zero-bit excess itself has order $n^{1/4}$ by \eqref{eq:curve}.

A general classification for multiple optimal allocations remains open. In
particular, it is unclear whether fluctuations in frequently used
actions can force a sequence of smaller corrections. Unknown laws
raise a further problem, since the scheduler must then learn the
active columns or their means. On the empirical side, the independent
comparison at $\ell=2048$ estimates only the saving of $\re$ over
$\po$, the exploratory schedule altered both the coding rule and the
timing of the packets, and the cost curve in
Theorem~\ref{thm:quarter} remains untested.

\clearpage
\appendix
\section{Paired Intervals and Reproducibility}\label{app:exp}
For both outcomes in each model, we form the paired difference
$\po$ minus $\re$ within each independent replication.
The intervals estimate the expected differences on new paths under
the same fixed rules. Pairing can greatly reduce the variance, but
the finite-sample bound also depends on the range of the difference.

\subsection{Joint coverage for the four comparisons}
For each comparison, consider $n_{\mathrm{rep}}$ independent paired
differences in a common interval of deterministic length
$R_{\mathrm{span}}$. We bound the expectation of their sample mean,
which equals the average of their individual expectations. In Pair,
we first use differences of clipped quantities and then account for
clipping bias as described below.

Let $\mathrm{SE}$ be the sample standard deviation with denominator
$n_{\mathrm{rep}}-1$ divided by $\sqrt{n_{\mathrm{rep}}}$. For each
sign, we rescale the signed differences affinely to $[0,1]$ and apply
the one-sided empirical Bernstein bound of Maurer and Pontil
\cite[Theorem~11]{mp} with error probability $0.05/8$. A union bound
gives the simultaneous half-width before any clipping correction,
\begin{equation}\label{eq:bern}
 \sqrt{2q_{\mathrm{EB}}}\,\mathrm{SE}+
 \frac{7R_{\mathrm{span}}q_{\mathrm{EB}}}{3(n_{\mathrm{rep}}-1)},\qquad
 q_{\mathrm{EB}}=\ln(16/0.05).
\end{equation}
In D3 each dominant score increases by at least $\phi(0.25)$ per step,
so all metrics lock by $t_{\max}=\ceil{L/\phi(0.25)}$.
Both raw paired differences use $R_{\mathrm{span}}=2t_{\max}$.

\subsection{Clipping and bias bounds for model Pair}
The following bounds apply to the initial and confirmation studies at
$\ell=2048$. Set $t_0=\ceil{10L}$, $k_{\mathrm{cap}}=\ceil{14L}$ and
$t_1=t_0+k_{\mathrm{cap}}$. The sum of the two dominant scores gains at
least $\phi(0)+\phi(1/2)>0.2$ each round, forcing a first lock by
$t_0$. Each individual increment is at least $-0.01$, leaving a
deficit of at most $L+0.01t_0$ in the other score. The common finishing
rule gives that score mean gain greater than $0.189$ with range below
$0.41$. The budget covers $t_1$ rounds. Extending the finishing rule
for $k_{\mathrm{cap}}$ rounds and applying Hoeffding's inequality yields
\begin{equation}\label{eq:tailprob}
 \Prb(\tau-\sigma>k_{\mathrm{cap}})\le
 p_{\mathrm{tail}}:=\max\left\{10^{-100},
 \exp\left(-\frac{2(0.189k_{\mathrm{cap}}-L-0.01t_0)^2}
                   {0.41^2 k_{\mathrm{cap}}}\right)\right\}.
\end{equation}
The confirmation study used the floor in \eqref{eq:tailprob} to avoid
underflow. In the initial study the exponential term rounded to zero
in floating-point arithmetic. All four initial intervals still contain
zero after adding the analytical bias corrections below using the
unrounded exponential term.

Through $t_1$ the log capital in the negative direction is at most
$t_1\ln(1+0.01/0.98)<\ell$, since both full contrasts are nonnegative.
Substituting $x\in\{0,1/2,1\}$ shows that the other nine wagers for
the upward test have one-step log gains at most $(\phi(x)+0.01)/1.7$.
The dominant score at an upward lock is at most $L+0.4$. The sum of
the other nine capitals divided by $\exp(L)$ is therefore at most
\[
 9\exp\big((L+0.4+0.01t_1)/1.7-L\big)<1-\exp(-0.005).
\]
At an upward lock the ten capitals sum to at least $\exp(L)$.
It follows that on $\tau-\sigma\le k_{\mathrm{cap}}$ the two dominant
scores at their respective locks belong to $[L-0.005,L+0.4]$.

By \eqref{eq:cost}, the statistic
$T^\circ=\Ov+\Waste+\zeta$ has the same expectation as $T-v\ell$
in this square model. Include the latent full observation in the
round filtration even when both metrics lock at the first inspection
of a $\Full$ round. The lock times and $\tau$ remain bounded stopping
times in this filtration. The unpaid tail saves at most 36 segments and a balance
below four adds at most three, so $-36\le\zeta\le3$. The two
finishing actions contribute about $2.135$ or $1.956$ per round to
the already locked metric's expenditure. Clip the gap to
$[0,k_{\mathrm{cap}}]$ and $T^\circ$ to the interval
\begin{equation}\label{eq:clip}
 [\,v(\ln10-0.005)-36,\quad v(\ln10+0.4)+3+2.2k_{\mathrm{cap}}\,].
\end{equation}
Use $2k_{\mathrm{cap}}$ and twice the length of \eqref{eq:clip} as the
respective paired ranges in \eqref{eq:bern}.

Each method's mean gap removed by clipping is in $[0,Hp_{\mathrm{tail}}]$,
so add $Hp_{\mathrm{tail}}$ to the paired gap radius. On exceptional paths
there are at most $H/4$ rounds, the absolute log increment is below
$0.4$, and the sum of prices is below 184. It follows that
$|\Ov|\le184(0.4H/4+\ell)$, $\Waste\le H+36$, and $|T^\circ|\le21H$.
The clipping error is therefore below $25H$ per method, which adds
$50Hp_{\mathrm{tail}}$ to the paired cost radius. The joint coverage
calculation assumes independent replications and exact arithmetic.
We report rounded endpoints from the pseudorandom replications.

For the four intervals in Table~\ref{tab:confirm}, the range term
in \eqref{eq:bern} accounts for about 96--97\% of each half-width.
It contributes about 26 segments for cost and 12 rounds for the gap
in Pair, and about 8 rounds for each outcome in D3.

\subsection{Experimental design and implementation details}
The simulation records use the identifiers DF1--DF4 for Studies~1--4,
respectively. Study~1 compares the rules across targets. Study~2 tests
wider quantization ranges with saturation. Study~3 repeats the
comparison at $\ell=2048$ on independent paths with the rules fixed
in advance. Study~4 tests projection in the three-score model
of \eqref{eq:proj-test}.

For each model and target in Study~1, we minimized development cost over
$\alpha_0\in\{1,2\}$, $j_0\in\{1,2,3\}$ and $k_{\min}\in\{2,3\}$.
We broke ties first by total gap, then by total bits and finally by
a fixed ordering. Both models at $\ell=2048$ and Pair at $h=240$
used 96 development paths and 1,536 independent test paths per cell.
The other cells used 24 and 256. Study~3 compared only $\po$ and $\re$
at $\ell=2048$, fixing $(\alpha_0,j_0,k_{\min})$ at $(2,1,3)$ for
Pair and $(2,2,2)$ for D3. We analyzed all $65{,}536$ new pairs
per model once. Study~2 used 512 pairs per cell and Study~4 used 512 per
target, with common inputs across the two $\kappa$ values. Both
studies use marginal normal approximations for their intervals.

\paragraph{Exit rates.}
For $\re$ and $\Pro$, the exit rate is the fraction of runs in which
any coordinate overflows in the initial packet or an update, the
initial $\omega$ exceeds its cap, or a public check fails. These checks reject
a block if it would decrease a count, make no progress or exceed the
remaining budget. They also limit the change in the public prediction.
For $\Pro$ they enforce the additional bounds on nonanchor targets
in Algorithm~\ref{alg:proj}. A failed public check adds no query
and leaves the count of valid packets unchanged. Neither reaching
the final scale nor stopping at the first lock counts as an exit.

\paragraph{Implementation details.}
Study~2 used half-width $\omega(w+4w^{0.9})$, at least four bits per
coordinate and all cells, with saturation and no extra signal.
Each scheduled count was at least the current count. We used $\alpha_0=j_0=2$,
the finite endpoint of the last initial cell and a cap of $64L^{0.05}$
on $\omega$. Study~4 used $H=10000\ell$, anchor 1, $j_0=2$, $k_{\min}=3$
and final scale $1/4$, with $\alpha_0=2$ for the full-dimensional
rule. After the first lock all rules chose the lowest-index unlocked
metric.

We used GNU C++ 12.4 and Python 3.12.3. In Studies~1--3, \texttt{mix64}
separated streams by model, target, stage and replication while
preserving common potential inputs by round. Each record below
represents one rule on one input. Totals include rules outside the
reported comparisons. The sample sizes in the interval calculations count pairs.

\begin{center}
\small
\begin{tabular}{@{}lllr@{}}
\toprule
Study & Role & Root seed (hex) & Rule-path records\\
\midrule
DF1 & Initial comparison & \texttt{444631093812} & 57,600\\
DF2 & Saturation variant & \texttt{444632847215} & 11,264\\
DF3 & Independent confirmation & \texttt{44463397ABCE} & 262,144\\
DF4 & Projection & \texttt{44463419BA57} & 16,384\\
\bottomrule
\end{tabular}
\end{center}

We checked the cost decomposition, bit budgets and replay consistency
as well as the response to changes in unpaid terminal outcomes.
The stated laws suffice for new samples, but exact replay of the
reported paths also requires the stream mapping and the simulator
implementation, including the bases and coordinate order used for
quantization.

\section{Two Further Coefficients for the Same Mean Program}\label{app:same}
Two actions suffice for the upper bounds in the last two rows of
Table~\ref{tab:map}, while the lower bounds allow all three.
Each action adds a private perturbation with the same law to its
own mean column and returns a constant public symbol. The scheduler
chooses each action before observing the perturbation, so the
independent signs can be indexed by round. The identity \eqref{eq:cost}
and the bounds on the lock gap and score deficit in \eqref{eq:gap}
remain valid, since their proofs use only positive prices and
nonnegative reduced costs. Here $\lambda=\one/2$ and every reduced
cost is zero.

\subsection{One transverse sign}
Take noise $\xi \Upsilon_{\perp}$ for each action. The two scores still sum
to twice the round number. For an integer target $n$ and mean excess
at most $K$, set $l_0=\ceil{1000(1+K)}$. By \eqref{eq:lag}, with
probability bounded away from zero there is no lock by $n-l_0$ and
$|D_{n-l_0}|<8l_0$. Fix a reply string and condition on the independent
tapes. On the branch without locks, the schedule before that time is
then fixed, and its imbalance is a shift of a sum of $n-l_0$
independent signs. The scalar bound of Lemma~\ref{lem:pair} and a
union bound therefore give $c'\le C_K2^bn^{-1/2}$.

For noninteger $\ell$, take $n=\ceil{\ell}$. The first lock still occurs
by $n$ and the last lock no earlier than $n$. The deficit argument gives
$\tau-\ell\ge(3/13)(\ell-\sigma)$, which is at least
$(3/13)(l_0-1)$ on $\sigma\le n-l_0$. Increasing $l_0$ by a constant
therefore gives $b\ge\tfrac12\log_2\ell-O_K(1)$.

\subsection{Two independent private signs}
For noise $(\xi_1,\xi_2)\st/8$, assume that the mean excess is at
most $K$. Then $\E\norm{S(\sigma)-\ell\one}\le C_K$. Repeat the
argument leading to \eqref{eq:retain} and the subsequent deletion
step in score coordinates. In defining $\Good$ and $\mathrm{Typ}_i$,
use the score error at the first lock in place of the count-coordinate
error. Keep the endpoint bound, the requirement of an actual first
lock and the conditional probability thresholds $\delta_{b-i}$ for
strings of length $i$, but omit the active count requirements.
This still retains probability at least $1/2$.
Bounded increments force at least $c'\ell$ rounds before a first lock.
Fix a reply string, the independent tapes and all signs after
$t_0=\floor{c'\ell/2}$.

For two retained histories, define $x$ as the difference of their
scores at $t_0$, earlier minus later, as in \eqref{eq:x}.
At the earlier first lock, retain only the later history's actual prefix
and resample the future as in \eqref{eq:restart}, releasing the old
future. Under this fresh law, $\mathrm{Typ}_i$ has probability at
least $\delta_{b-i}$. On this event, defined before deletion,
$\Good$ holds and no further replies are sent. For large
$\Lambda=\norm{x}$, it takes
at least $c''\Lambda$ further rounds to come within $2K_2$ of the target
increment $x$.

On the branch without new replies or locks, the fixed random tapes
determine the actions. Without conditioning on success, leave the
first $\floor{c''\Lambda}$ sign pairs of this fresh continuation random
and fix all later signs. The two counts of positive signs lie within
$\Lambda^{0.6}$ of their means, apart from an event of probability
exponentially small in $\Lambda^{0.2}$. For each of two successful
count vectors, choose a witnessing ordering. By the earlier lock, both
paths have used all the reserved signs. Their score difference, earlier
minus later, is bounded below by $-2K_2$ in each coordinate. For
simultaneous locks this follows from the endpoint bounds. Otherwise,
restarting from the later path's actual prefix gives nonnegative
expected future gains and, by retention, bounded expected terminal error.

As in Section~\ref{sec:lower}, group the two-dimensional count
contributions by unit bins of their coordinate sum. Each bin contains
only a bounded number of feasible integer count pairs, since a
difference with bounded sum and both entries bounded below is bounded.
There are $O(\Lambda^{0.6})$ bins, and each count pair has probability
$O(\Lambda^{-1})$ before selecting successes. Integrating over the
fixed later signs gives $\delta_{b-i}\le C_K\Lambda^{-0.4}$, and the
compatible diameter at $t_0$ is at most $C_K(1+b-i)^5$.
Apply the two-dimensional bound \eqref{eq:small} at $t_0$ and sum
over strings as in \eqref{eq:strong} to obtain
$b\ge\log_2\ell-O_K(1)$.

\paragraph{Upper bounds for both laws.}
Use only actions $+$ and $-$. Their two mean columns form an invertible
matrix, with optimal counts and prices both equal to $(1/2,1/2)\st$.
The one-dimensional transverse noise has no nonzero nonnegative
direction in count coordinates. In the two-dimensional case, each
action has hidden rank two, which violates \eqref{eq:abs} on any proposed
support. Theorem~\ref{thm:square} then gives both matching upper bounds.

\clearpage
\section{Notation}\label{app:notation}

\begin{table}[ht]
\caption{Notation. The score target $\ell$ corresponds to a betting
capital threshold $h$ in Section~\ref{sec:bet}.}\label{tab:notation}
\centering\small
\begin{tabular}{@{}>{\raggedright\arraybackslash}p{.255\linewidth}>{\raggedright\arraybackslash}p{.68\linewidth}@{}}
\toprule
Symbol & Meaning\\
\midrule
$n_{\mathrm{met}},\Aset,c_a,H$ & Number of metrics, action set, action cost and spending limit\\
$A_{a,k},Y_{a,k}$ & Public symbol and score increment on use $k$ of action $a$\\
$S,N,\sigma,\tau_j,\tau$ & Scores, counts, first lock, lock of metric $j$
and termination. If metric $j$ never locks, $\tau_j=\tau$ by
Definition~\ref{def:protocol}.\\
$\ell,b,K$ & Score target, pathwise bit budget and fixed cost allowance\\
$T,V_b,B_K$ & Cost, optimal mean cost with $b$ bits and least bits for allowance $K$\\
$U,u,J,p,\Vsp$ & Mean matrix, optimal allocation, active set, its size and active span\\
$\lambda,g_a,v$ & Dual prices, reduced cost and unit-target optimum\\
$Z,R,\Xi_a$ & Count-coordinate increment, its running sum and centered action sum\\
$G_a,G,r,\disp_i$ & Hidden spaces, their sum, its dimension and atom differences\\
$s,\suppset,\chi,I_p$ & Direction, positive support, absorption indicator and identity matrix\\
$\Delta,\Ov,\Waste,\zeta$ & Excess-cost bound, overshoot weighted by dual prices, post-lock expenditure and accounting adjustment\\
$m_a,\mathrm{Err}_\sigma$ & Scale $1+(x_a)_+$ and count-coordinate error at the first lock\\
$\E,\Good,\mathrm{Typ}_i$ & Expectation, conditional error bound event and typical $i$-bit histories\\
$L,F,\eta,\omega,w$ & Level sufficient for a lock, basis, coordinates, multiplier and scale\\
$\mathrm{Bal},\mathrm{Visit}_{t,k}$ & Transverse sum and joint visit to the band and ball in Section~\ref{sec:bal}\\
$D_t,\rho$ & Imbalance and number of rounds $n-t$ left when the initial
public phase ends in Section~\ref{sec:multi}\\
$\win_{ij},X_{\Dr},X_{\En}$ & Defender win indicator and the defender and entrant contrasts\\
$\pi_{jk},\theta,\gamma,h$ & Mixture weight, null boundary, wager and capital threshold\\
$\Full,\Quick,\Phi_i$ & Complete and short rounds in Pair, and differences
between successive log gains in Section~\ref{sec:pair}\\
$\Psi_i,\Gamma_i$ & Baseline and bonus draws for metric $i$ in D3\\
$\Upsilon_{\perp}$ & Transverse noise vector $(1,-1)\st/8$ in Section~\ref{sec:end}\\
\bottomrule
\end{tabular}
\end{table}

\section*{Use of generative AI}
Heshun Fan takes full responsibility for this article.
OpenAI Codex was used to translate text from Chinese into English.

\end{document}